\documentclass[11pt,twoside]{article}
\usepackage{amssymb,mathrsfs,amsmath,amsfonts,amsthm,enumitem}
\usepackage[bookmarksnumbered,colorlinks,plainpages]{hyperref}
\hypersetup{linkcolor=red,anchorcolor=green,citecolor=cyan,urlcolor=red,
 pdftitle={Hardy Spaces on Product Spheres},pdfauthor={}}
\allowdisplaybreaks \numberwithin{equation}{section}
\renewcommand{\thefootnote}{\fnsymbol{footnote}}
\newtheorem{thm}{Theorem}[section]
\newtheorem{lem}[thm]{Lemma}
\newtheorem{prop}[thm]{Proposition}
\newtheorem{cor}[thm]{Corollary}
\theoremstyle{definition}
\newtheorem{defn}[thm]{Definition}
\newtheorem{rem}[thm]{Remark}
\newcommand{\nm}[3]{\lVert #1\rVert_{L^{#2}(#3)}}
\newcommand{\hn}[2]{\lVert #1\rVert_{H^p(#2)}}
\newcommand{\one}{\mathbf 1}
\newcommand{\dist}{\operatorname{dist}}
\newcommand{\supp}{\operatorname{supp}}
\newcommand{\spc}{\mathrm{sp}}
\newcommand{\HH}{\mathcal H}
\newcommand{\area}{\mathscr S}
\newcommand{\Q}{\mathcal Q}
\newcommand{\Mstr}{M_{\mathrm{str}}}
\newcommand{\dd}{\,d}
\newcommand{\dt}{\frac{dt}{t}}
\newcommand{\ds}{\frac{ds}{s}}
\newcommand{\inner}[2]{\langle #1,#2\rangle}

\newcommand{\eps}{\varepsilon}
\DeclareMathOperator{\diam}{diam}
\begin{document}
\baselineskip=15pt
\renewcommand{\arraystretch}{2}
\arraycolsep=1pt
\linespread{1.1}

\title{\bfseries\Large Hardy Spaces on Product Spheres}
\date{}

\newcommand{\authorblock}{%
	\begin{minipage}{\dimexpr\textwidth-2\tabcolsep\relax}
		\centering
		{\large\bfseries
			Jiecheng Chen\textsuperscript{1}\quad
			Dashan Fan\textsuperscript{1,2}\quad
			Shengrui Lin\textsuperscript{1,\ensuremath{\ast}}\quad
			Meng Wang\textsuperscript{3}\par}
		
		\vspace{0.8em}
		\small
		\textsuperscript{1}\,School of Mathematical Sciences,
		Zhejiang Normal University, Jinhua 321004, China\par
		
		\vspace{0.25em}
		\textsuperscript{2}\,Department of Mathematical Sciences,
		University of Wisconsin--Milwaukee,\\
		Milwaukee, WI 53211, USA\par
		
		\vspace{0.25em}
		\textsuperscript{3}\,School of Mathematical Sciences,
		Zhejiang University, Hangzhou 310058, China\par
		
		\vspace{0.65em}
		\renewcommand{\arraystretch}{1.12}%
		\begin{tabular}{@{}l@{\enspace}l@{\qquad}l@{\enspace}l@{}}
			\textit{J. Chen} &
			\href{mailto:jcchen@zjnu.edu.cn}
			{\nolinkurl{jcchen@zjnu.edu.cn}} &
			\textit{D. Fan} &
			\href{mailto:fan@uwm.edu}
			{\nolinkurl{fan@uwm.edu}}\\
			\textit{S. Lin} &
			\href{mailto:linshengrui@zjnu.edu.cn}
			{\nolinkurl{linshengrui@zjnu.edu.cn}} &
			\textit{M. Wang} &
			\href{mailto:mathdreamcn@zju.edu.cn}
			{\nolinkurl{mathdreamcn@zju.edu.cn}}
		\end{tabular}
	\end{minipage}%
}

\author{\authorblock}

\begingroup
\hypersetup{urlcolor=black}
\renewcommand{\arraystretch}{1}%
\maketitle
\renewcommand{\thefootnote}{\ensuremath{\ast}}%
\footnotetext[1]{Corresponding author.}
\endgroup

\maketitle
\begin{center}
\begin{minipage}{15.2cm}\small
\textbf{Abstract}\quad
Let $Z=S^{d_1-1}\times S^{d_2-1}$, where $d_1,d_2\geq2$.
For $0<p\leq1$, we prove that
\[
\|f\|_{H^p(Z)}
\asymp\|\mathcal R f\|_{L^p(Z)}
\asymp\|\mathcal N_\beta f\|_{L^p(Z)}
\asymp\|\mathscr S f\|_{L^p(Z)},
\]
where $\mathcal R$, $\mathcal N_\beta$ and $\mathscr S$ denote
the radial maximal function, the nontangential maximal function
and the full area integral, respectively.
We also establish the corresponding characterizations for the
spectral Poisson semigroup, extending the results of Chen, Fan,
Hu and Wang \cite{r18} from $p=1$ to $0<p\leq1$.
Moreover, using a truncated Calder\'on reproducing formula,
we obtain an atomic decomposition of $H^p(Z)$ for the full
range $0<p\leq1$.
\par\noindent{\bf MR(2020) Subject Classification}\quad 42B30,  42B25, 42B35
\end{minipage}
\end{center}

\section{Introduction}
\hspace{4mm}
Hardy's study of the integral means of analytic functions~\cite{r1}
led to the classical theory of Hardy spaces on the disc.
Stein and Weiss~\cite{r2} developed a higher-dimensional theory
based on systems of conjugate harmonic functions.
Fefferman and Stein~\cite{r3} gave real-variable characterizations
of $H^p(\mathbb{R}^d)$ and established distributional inequalities
relating the nontangential maximal function to the Lusin area integral.
On the unit sphere, Colzani~\cite{r7,r8} defined $H^p$ using the
radial maximal function of the Poisson integral and proved that
the radial and nontangential maximal functions give equivalent
quasi-norms.

We study these characterizations on a product of two unit spheres.
Let $d_1=n$ and $d_2=m$, where $n,m\geq2$. For $i=1,2$, let
$X_i=S^{d_i-1}$ be the boundary of the open unit ball $B^{d_i}$
in $\mathbb{R}^{d_i}$, and let $\sigma_i$ be normalized surface
measure on $X_i$. Set $Z=X_1\times X_2$ and
$\mu=\sigma_1\otimes\sigma_2$. In the one-parameter setting we
write $X=X_i$, $d=d_i$ and $\sigma=\sigma_i$.
We write $|E|$ for the measure of Euclidean space. 
For $x,y\in X$, let $\dist(x,y)=\arccos(x\cdot y)$ and geodesic ball
$B(x,r)=\{y\in X:\dist(x,y)<r\}$. By rotational invariance,
$V(r)=\sigma(B(x,r))$ is independent of $x$ and satisfies
$V(r)\asymp\min\{r^{d-1},1\}$. With our normalization, the Poisson
kernel and the Poisson integral on the ball are given by
\[
 P_z(y)=\frac{1-|z|^2}{|z-y|^d},
 \qquad \mathcal{P}_zg=\inner{g}{P_z},
 \qquad z\in B^d,\quad y\in X.
\]
For a function $f$ on $Z$, denote its product Poisson integral by
\[
 u(z_1,z_2)=(\mathcal{P}_{z_1}\otimes\mathcal{P}_{z_2})f,
 \qquad (z_1,z_2)\in B^{d_1}\times B^{d_2}.
\]
For $0<\theta<\pi/2$ and $x\in X$, define $\Gamma_\theta(x)=\{(1-\tau)x+\tau a:0<\tau\leq1,\ |a|<\sin\theta\}$. 
For $\alpha,\beta\in(0,\pi/2)^2$, write
$\Gamma_\alpha(x)=\Gamma_{\alpha_1}(x_1)\times
\Gamma_{\alpha_2}(x_2)$ and set $\delta_i=1-|z_i|$.
The radial maximal function, the nontangential maximal function
and the area integral are defined by
\begin{align*}
 \mathcal{R}f(x)
 &=\sup_{0<r_1,r_2<1}|u(r_1x_1,r_2x_2)|,\\
 \mathcal{N}_\beta f(x)
 &=\sup_{z\in\Gamma_\beta(x)}|u(z)|,\\
 \mathcal{A}_\alpha f(x)^2
 &=\int_{\Gamma_\alpha(x)}|\nabla_1\nabla_2u(z)|^2
 \prod_{i=1}^2\delta_i^{2-d_i}\dd z_i.
\end{align*}
Here $\nabla_i$ denotes the Euclidean gradient in the $i$th
ball. We denote the corresponding one-parameter operators on $X_i$
by $\mathcal{R}_i$, $\mathcal{N}_i$ and $\mathcal{A}_i$. We allow complex-valued functions and
Hilbert space-valued slices.

\begin{defn}\label{def:hardy}
Let $0<p\leq1$. The Hardy spaces $H^p(X_i)$ and $H^p(Z)$ are
the completions of $C^\infty(X_i)$ and $C^\infty(Z)$, respectively,
with respect to the quasi-norms
\[
 \hn g{X_i}=\nm{\mathcal{R}_i g}p{X_i},
 \qquad
 \hn fZ=\nm{\mathcal{R}f}pZ.
\]
\end{defn}
Finite spherical harmonic sums are dense in these spaces, since
the spherical harmonic expansion of a smooth function converges
in the $C^\infty$ topology.
Gundy and Stein~\cite{r12} characterized $H^p$ on the bidisc
in terms of nontangential maximal functions and area integrals.
For the forward estimate, Merryfield~\cite{r13}, Sato~\cite{r14}
and Chen~\cite{r15} independently obtained distributional
inequalities controlling the area integral by the nontangential
maximal function on product domains. Chen~\cite{r16} later gave
a proof of the one-parameter estimate using Carleson measures.
Lin, Chen, Fan, and Wang~\cite{r17} established the forward $L^p$ estimate for the the area integral and nontangential maximal function on $Z$, which can be stated as follows. 

\begin{thm}[\cite{r17}]\label{prop:forward}
Let $0<p\leq1$ and fix $\alpha,\beta\in(0,\pi/2)^2$.
For $g\in C^\infty(X_i)$ and $f\in C^\infty(Z)$, we have
\[
 \nm{\mathcal{A}_i g}p{X_i}
 \lesssim\nm{\mathcal{N}_i g}p{X_i},
 \qquad
 \nm{\mathcal{A}_\alpha f}pZ
 \lesssim\nm{\mathcal{N}_\beta f}pZ.
\]
\end{thm}

At $p=1$, Chen, Fan, Hu and Wang~\cite{r18} obtained
characterizations of $H^1(Z)$ under cancellation in each variable
using Riesz transforms, maximal functions and area integrals.
Their results treat both the ball and the spectral Poisson
extensions. For the reverse estimate on
$\mathbb{R}^{d_1}\times\mathbb{R}^{d_2}$, Chen~\cite{Chen2026}
proved that the nontangential maximal function $\mathcal{N}$ and
the area integral $\mathcal{A}$ of the product Poisson extension
satisfy
\[
 |\{\mathcal{N}>\lambda\}|
 \lesssim |\{\mathcal{A}>\lambda\}|
 +\lambda^{-2}\int_{\{\mathcal{A}\leq\lambda\}}
 \mathcal{A}^2\dd x,
 \qquad \lambda>0.
\]

To state the result for general $f$, let $E_i$ denote averaging
in the $i$th variable, extended to distributions by duality.
Write $f=f_{11}+f_{10}+f_{01}+f_{00}$, where
\begin{equation}\label{eq:blocks}
 \begin{aligned}
 f_{11}&=(I-E_1)(I-E_2)f,& f_{10}&=(I-E_1)E_2f,\\
 f_{01}&=E_1(I-E_2)f,& f_{00}&=E_1E_2f.
 \end{aligned}
\end{equation}
Only $f_{11}$ contributes to $\mathcal{A}_\alpha f$.
Writing $f_{10}=g_{10}(x_1)$, $f_{01}=g_{01}(x_2)$ and
$f_{00}=c$, we define the full area integral functions by
\begin{align*}
 \area f
 =\big[(\mathcal{A}_\alpha f_{11})^2
 +(\mathcal{A}_1g_{10})^2+(\mathcal{A}_2g_{01})^2+|c|^2\big]^{1/2},\quad
 \area_i g
 =\big[(\mathcal{A}_i(I-E_i)g)^2+|E_i g|^2\big]^{1/2}.
\end{align*}
Our first main result gives the maximal and area characterizations
of the Hardy spaces.

\begin{thm}\label{thm:ball}
Let $0<p\leq1$ and fix $\alpha,\beta\in(0,\pi/2)^2$.
The following equivalences hold for smooth functions and extend
to the spaces in Definition~\ref{def:hardy}.
\begin{align*}
 \hn g{X_i}&=\nm{\mathcal{R}_i g}p{X_i}
 \asymp\nm{\mathcal{N}_i g}p{X_i}\asymp\nm{\area_i g}p{X_i},\\
 \hn fZ&=\nm{\mathcal{R}f}pZ
 \asymp\nm{\mathcal{N}_\beta f}pZ\asymp\nm{\area f}pZ.
\end{align*}
In particular, if $E_1f=E_2f=0$, then
$\hn fZ\asymp\nm{\mathcal{A}_\alpha f}pZ$.
All admissible choices of fixed constants $\alpha$,$\beta$ give the same completions.
\end{thm}
Let $\HH_{i,k}$ denote the space of spherical harmonics of degree
$k$ on $X_i$, and write
$\mathscr{P}_{i,N}=\bigoplus_{k=0}^N\HH_{i,k}$. For $0<p\leq1$, set
\begin{equation}\label{eq:exponents}
 N_i=\big\lfloor(d_i-1)(1/p-1)\big\rfloor,
 \qquad
 \eps_i=p(N_i+1)-(d_i-1)(1-p)>0.
\end{equation}
On the one-parameter case we omit
the index $i$. Then, we have the definition of one-parameter spherical $(p,2,N)$--atoms as follows.  

\begin{defn}[\cite{r7,r8}]\label{def:oneatom}
Fix a sufficiently small constant $r_0>0$. A \emph{local
$(p,2,N)$-atom} is a function $a\in L^2(X)$ supported in a
geodesic ball $B$ of radius $r_B<r_0$ such that
\[
 \nm a2X\leq\sigma(B)^{1/2-1/p},
 \qquad
 \int_X a(x)\overline{Y(x)}\dd\sigma(x)=0
 \quad\text{for every }Y\in\mathscr{P}_N.
\]
A \emph{global atom} is any function $a\in L^2(X)$ with
$\nm a2X\leq1$. Its supporting ball is $X$.
\end{defn}
Coifman~\cite{r4} established the atomic characterization of
$H^p(\mathbb{R})$, and Latter~\cite{r5} obtained the corresponding
result in higher dimensions. Coifman and Weiss~\cite{r6} developed
an atomic theory on spaces of homogeneous type.
On the sphere, Colzani~\cite{r7,r8} proved an atomic decomposition
using regular atoms with cancellation against spherical harmonics
and exceptional atoms to account for the compactness of the sphere.
We give a new proof of the one-parameter decomposition by
combining a truncated Calder\'on reproducing formula with the
tent space atomic decomposition in~\cite[Theorem~1.6]{r19}.

\begin{thm}\label{thm:oneatom}
Let $0<p\leq1$. Every $g\in H^p(X)$ admits a decomposition
$g=\sum_j\lambda_ja_j$ into atoms of Definition~\ref{def:oneatom},
with convergence in $H^p(X)$ and in the sense of distributions.
Moreover,
\[
 \hn gX^p\asymp\inf_{g=\sum_j\lambda_ja_j}\sum_j|\lambda_j|^p,
\]
where the infimum is taken over all such decompositions.
\end{thm}

We next introduce the notation needed for the definition
of product atoms on $Z$. 
For each $i=1,2$, fix a finite family of adjacent dyadic systems
on $X_i$ as in Hyt\"onen and Kairema~\cite{r20}. We take $X_i$
as the root of each system and normalize its scale to one.
Each dyadic cube $I\subset X_i$ has a center $c_I$ and a side
length $\ell(I)$ satisfying
\[
 B(c_I,c_0\ell(I))\subset I\subset B(c_I,C_0\ell(I)),
 \qquad |I|\asymp\min\{\ell(I)^{d_i-1},1\}.
\]
By adjacency, every geodesic ball is contained in a cube of
comparable measure in one of these systems. Write
$CI=B(c_I,C\ell(I))$ and $CR=(CI)\times(CJ)$ for $R=I\times J$,
with the convention that an enlarged root is the whole sphere.
For a pair of dyadic systems $\mathscr{D}$, let
$\mathscr{M}_{\mathscr{D}}(U)$ denote the dyadic rectangles
maximal under inclusion among those contained in an open set
$U\subset Z$. The uncentered strong maximal operator on $Z$ is defined by
\[
 \Mstr h(x)=\sup_{B_1\times B_2\ni x}
 \frac{1}{|B_1\times B_2|}\int_{B_1\times B_2}|h(y)|\dd\mu(y),
\]
where each $B_i$ is a geodesic ball in $X_i$, possibly
equal to $X_i$ itself. Let $M_i$ be the uncentered Hardy--Littlewood
maximal operator in the $i$th variable. Since
$\Mstr h\leq M_1M_2(|h|)$, the $L^2$ boundedness of $M_i$
and Chebyshev's inequality give, for $0<\theta<1$,
\begin{equation}\label{eq:halo}
 U^{(\theta)}:=\{x\in Z:\Mstr\one_U(x)>\theta\},
 \qquad |U^{(\theta)}|\lesssim_\theta |U|.
\end{equation}

\begin{defn}\label{def:strong}
Fix a pair of dyadic systems $\mathscr{D}$ and a nonempty open
set $U\subset Z$. Let $C_*$ be a sufficiently large geometric
constant and set $V=U^{(\theta)}$, where $\theta>0$ is chosen
small enough that $C_*R\subset V$ for every
$R\in\mathscr{M}_{\mathscr{D}}(U)$. A \emph{strong product atom} associated with $\mathscr{D}$ and
$U$ is a function $a\in L^2(Z)$ supported in $U$ such that
$\nm a2Z^2\leq |V|^{1-2/p}$ and
\[
 a=\sum_{R\in\mathscr{M}_{\mathscr{D}}(U)}a_R
 \quad\text{in }L^2(Z),
 \qquad
 \sum_{R\in\mathscr{M}_{\mathscr{D}}(U)}
 \nm{a_R}2Z^2\leq |V|^{1-2/p}.
\]
Each $a_R$ is supported in $R$ and, for $i=1,2$, satisfies
\[
 \int_{X_i}a_R(x_1,x_2)\overline{Y(x_i)}\dd\sigma_i(x_i)=0
 \qquad\text{for every }Y\in\mathscr{P}_{i,N_i}
\]
for almost every value of the other variable.
\end{defn}

For $i=1,2$, fix a real orthonormal basis
$\{e_{i,\nu}\}_{\nu=1}^{q_i}$ of $\mathscr{P}_{i,N_i}$ consisting
of spherical harmonics, where $q_i=\dim\mathscr{P}_{i,N_i}$.

\begin{defn}\label{def:all}
A \emph{product atom} on $Z$ is a function of one of the
following four types.
\begin{enumerate}[label=\textup{(\roman*)},topsep=3pt,itemsep=1pt]
 \item A strong product atom associated with one of the fixed
 pairs of dyadic systems.
 \item $a_1\otimes e_{2,\nu}$, where $a_1$ is a one-parameter
 atom on $X_1$ and $1\leq\nu\leq q_2$.
 \item $e_{1,\nu}\otimes a_2$, where $a_2$ is a one-parameter
 atom on $X_2$ and $1\leq\nu\leq q_1$.
 \item A function $a\in\mathscr{P}_{1,N_1}\otimes\mathscr{P}_{2,N_2}$
 satisfying $\nm a2Z\leq1$.
\end{enumerate}
The one-parameter atoms are those of Definition~\ref{def:oneatom}.
\end{defn}

Chang and R.~Fefferman~\cite{r9} decomposed $H^1(\mathbb{R}_+^1\times\mathbb{R}_+^1)$ functions into
atoms supported on open sets. Each atom was itself a sum of
pieces supported on rectangles. In~\cite{r10}, they proved the converse
estimate, established a product Calder\'on--Zygmund decomposition
and outlined the extension to $0<p<1$. See also
R.~Fefferman~\cite{r11} for the atomic decomposition of product $H^1$.
For products of spaces of homogeneous type, Han, Li, Pereyra
and Ward~\cite{r21} obtained a wavelet-based atomic
characterization for $p_0<p\leq1$, where $p_0$ depends on the
doubling exponents and the regularity of the wavelets. In this paper, we obtain the following atomic decomposition of $H^p(Z)$.

\begin{thm}\label{thm:productatom}
Let $0<p\leq1$. Every $f\in H^p(Z)$ admits an atomic decomposition
\[
 f=\sum_j\lambda_ja_j,
 \qquad \sum_j|\lambda_j|^p\lesssim\hn fZ^p,
\]
where each $a_j$ is a product atom in Definition~\ref{def:all}
and the series converges in $H^p(Z)$ and in the sense of
distributions. Conversely, for any sequence of product atoms
$\{a_j\}$ and any $\{\lambda_j\}\in\ell^p$, the series
$\sum_j\lambda_ja_j$ converges in both senses to some
$f\in H^p(Z)$ satisfying $\hn fZ^p\lesssim\sum_j|\lambda_j|^p$.
In particular,
\[
 \hn fZ^p\asymp\inf_{f=\sum_j\lambda_ja_j}\sum_j|\lambda_j|^p,
\]
where the infimum is taken over all such decompositions.
\end{thm}

The remainder of this paper is organized as follows.
In Section~\ref{sec:ball}, we establish the maximal function
and area integral characterizations of $H^p(Z)$.
In Section~\ref{sec:atoms}, we derive a truncated Calder\'on
reproducing formula and use it to prove the one-parameter
and product atomic decomposition theorems.
Finally, in Section~\ref{sec:spectral}, we establish the corresponding
characterizations in terms of the spectral Poisson semigroup
and compare them with those arising from the ball Poisson extension. 
Throughout the paper, $C$ denotes a positive constant that may
change from line to line. We write $A\lesssim B$ if $A\leq CB$
and $A\asymp B$ if both $A\lesssim B$ and $B\lesssim A$.
Subscripts on $\lesssim$ indicate additional parameter dependence.
The symbol $\one_E$ denotes the characteristic function of $E$.

\section{Maximal and area characterizations of Hardy spaces}\label{sec:ball}
\hspace{4mm}
We first record two geometric facts used throughout the proof. Write
$\delta(z)=1-|z|$ and $W_\theta(z)=\{x\in X:z\in\Gamma_\theta(x)\}$.
For fixed $0<\theta<\pi/2$,
\begin{equation}\label{eq.13}
 |x-z|\lesssim_\theta\delta(z)\quad(x\in W_\theta(z)),
\qquad \sigma(W_\theta(z))\asymp_\theta\delta(z)^{d-1}.
\end{equation}
Indeed, if $z=(1-\tau)x+\tau a$ with $|a|<\sin\theta$, then
$\delta(z)\geq\tau(1-\sin\theta)$ and $|x-z|\leq\tau(1+\sin\theta)$.
For $z=r\xi$ with $\xi\in X$, this gives the upper bound for $\sigma(W_\theta(z))$.
The reverse bound follows from
$B(r x,(1-r)\sin\theta)\subset\Gamma_\theta(x)$, since $W_\theta(z)$ contains a geodesic ball centered at $\xi$ with radius $c_\theta(1-r)$.
On $Z$ we write $W_\theta(z)=\prod_i W_{\theta_i}(z_i)$.
\begin{lem}\label{lem:radial}
For $0<p\le1$, $f\in C^\infty(Z)$, $g\in C^\infty(X_i)$, and fixed $\beta\in (0,\pi/2)^2$, 
\[
\nm{\mathcal{R}f}pZ\le\nm{\mathcal{N}_\beta f}pZ\lesssim\nm{\mathcal{R}f}pZ,\qquad
\nm{\mathcal{R}_i g}p{X_i}\le\nm{\mathcal{N}_{i}g}p{X_i}\lesssim\nm{\mathcal{R}_i g}p{X_i}.
\]
\end{lem}
\begin{proof}
Since each $r_ix_i\in \Gamma_{\beta_i}(x_i)$ for $x_i\in X_i$ and $0<r_i<1$, so the first inequality in each pair is immediate. Fix $0<q<p$ and
$z_i\in\Gamma_{\beta_i}(x_i)$. Applying the local $L^q$ estimate
for harmonic functions in each variable to the Poisson integral $u$ of $f$ gives
\[
 |u(z)|^q\lesssim
 \frac{1}{\delta_1^{d_1}\delta_2^{d_2}}
 \int_{D_1\times D_2}|u(w)|^q\dd w,
 \qquad D_i=B(z_i,\delta_i/4).
\]
In polar coordinates $w_i=r_i\omega_i\in D_i$, the radial interval
has length at most $\delta_i/2$ and
$|\omega_i-x_i|\leq 1-r_i+|w_i-z_i|+|z_i-x_i|\lesssim\delta_i$.
Thus, with $B_i=B(x_i,C\delta_i)$ and $M_i$ the Hardy--Littlewood
maximal operator in the $i$th variable,
\[
 |u(z)|^q\lesssim
 \frac{1}{\mu(B_1\times B_2)}
 \int_{B_1\times B_2}(\mathcal R f)^q\dd\mu
 \leq M_1M_2((\mathcal R f)^q)(x).
\]
Taking the supremum and using the boundedness of $M_i$ on $L^{p/q}(Z)$
proves the product estimate. The same argument applies in one variable.
\end{proof}

\begin{rem}\label{re1}
We identify the completion in Definition~\ref{def:hardy} with a space of
distributions. Fix orthonormal bases $\{Y_{k,\nu}\}_\nu$ of $\HH_{1,k}$
and $\{Y_{\ell,\omega}\}_\omega$ of $\HH_{2,\ell}$, and write
$\widehat f_{k,\nu,\ell,\omega}=\inner f{Y_{k,\nu}\otimes Y_{\ell,\omega}}$.
For $f\in C^\infty(Z)$, its Poisson integral satisfies
\[
 |u(z)|\leq\mu(W_\beta(z))^{-1/p}\nm{\mathcal N_\beta f}pZ
 \lesssim\mu(W_\beta(z))^{-1/p}\nm{\mathcal R f}pZ
\]
by Lemma~\ref{lem:radial}. Set $r_m=1-(m+2)^{-1}$. Since
$\sup_{m\geq0}r_m^{-m}<\infty$, the estimate \eqref{eq.13} gives
\begin{equation}\label{eq:distribution}
 |\widehat f_{k,\nu,\ell,\omega}|
\leq r_k^{-k}r_\ell^{-\ell}\nm{u(r_k\cdot,r_\ell\cdot)}{\infty}Z\lesssim(1+k)^{(d_1-1)/p}(1+\ell)^{(d_2-1)/p}\nm{\mathcal R f}pZ .
\end{equation}
For any Cauchy sequence $\{f_j\}$ in the radial quasi-norm $f\mapsto\nm{\mathcal{R}f}pZ$, \eqref{eq:distribution} gives coefficientwise convergence with a uniform polynomial bound. Since the multiplicities grow at most polynomially and the coefficients of smooth test functions decay rapidly, the limits
define a distribution $f$ and $f_j\to f$ in distributions. In particular,
the Poisson integrals and all their derivatives converge locally uniformly.
Taking radial suprema and applying Fatou's lemma gives
\[
 \nm{\mathcal R(f-f_j)}pZ^p
 \leq\liminf_{m\to\infty}\nm{\mathcal R(f_m-f_j)}pZ^p
 \longrightarrow0\quad(j\to\infty).
\]
Thus, we may identify $H^p(Z)$ with a subspace of
$\mathcal{D}'(Z)$. And the same reasoning applies on each $X_i$.
\end{rem}

We adapt the Euclidean argument of~\cite{Chen2026} to products of spheres.
For $\lambda>0$ set $\Theta_\lambda(s)=\min\{s^2,\lambda^2\}$ for $s\geq0$,
and let $\Phi_\lambda(F)=\int\Theta_\lambda(|F|)$ with respect to $\mu$ on $Z$ or the normalized surface measure on one--parameter. We will use
$\Theta_\lambda(\sum_{j=1}^m c_j a_j)\leq
m\sum_{j=1}^m\max\{1,c_j^2\}\Theta_\lambda(a_j)$ for $a_j,c_j\geq0$.
\begin{thm}\label{thm:fixed}
	Fix $\alpha,\beta\in(0,\pi/2)^2$. If $f\in L^2(Z)$ satisfies
	$E_1f=E_2f=0$, then, for every $\lambda>0$,
	\begin{equation}\label{eq:fixed}
		\Phi_\lambda(\mathcal{N}_\beta f)
		\lesssim \Phi_\lambda(\mathcal{A}_\alpha f).
	\end{equation}
	In particular,
	\[
	\mu\{\mathcal{N}_\beta f>\lambda\}
	\lesssim
	\mu\{\mathcal{A}_\alpha f>\lambda\}
	+\lambda^{-2}
	\int_{\{\mathcal{A}_\alpha f\leq\lambda\}}
	(\mathcal{A}_\alpha f)^2\,\dd\mu.
	\]
	The corresponding one-parameter estimates hold for mean-zero
	$L^2$ functions taking values in a Hilbert space, with constants
	independent of the Hilbert space.
\end{thm}
\begin{proof}[Proof of Theorem~\ref{thm:ball} assuming Theorem~\ref{thm:fixed}]
For $0<p<2$ and $s\geq0$,
\begin{equation}\label{eq:layer}
	\int_0^\infty \lambda^{p-3}\Theta_\lambda(s)\,\dd\lambda
	=\left(\frac{1}{p}+\frac{1}{2-p}\right)s^p.
\end{equation}
Multiplying \eqref{eq:fixed} by $\lambda^{p-3}$, integrating over
$\lambda\in(0,\infty)$, and applying Tonelli's theorem and
\eqref{eq:layer}, we obtain
\[
\nm{\mathcal{N}_\beta f}pZ
\lesssim_p \nm{\mathcal{A}_\alpha f}pZ
\qquad f\in L^2(Z),\quad E_1f=E_2f=0.
\]
The one-parameter part of Theorem~\ref{thm:fixed} gives the analogous
bound on each $X_i$. Now fix $0<p\leq1$ and $f\in C^\infty(Z)$.
Applying these bounds to the components in \eqref{eq:blocks}, we obtain
\begin{align*}
	\nm{\mathcal{N}_\beta f}pZ^p
	&\lesssim_p
	\nm{\mathcal{N}_\beta f_{11}}pZ^p
	+\nm{\mathcal{N}_1 g_{10}}p{X_1}^p
	+\nm{\mathcal{N}_2 g_{01}}p{X_2}^p
	+|c|^p \\
	&\lesssim_p
	\nm{\mathcal{A}_\alpha f_{11}}pZ^p
	+\nm{\mathcal{A}_1 g_{10}}p{X_1}^p
	+\nm{\mathcal{A}_2 g_{01}}p{X_2}^p
	+|c|^p \\
	&\lesssim_p \nm{\area f}pZ^p.
\end{align*}
For the converse estimate, observe that $0\in\Gamma_{\beta_i}(x_i)$. Evaluating the Poisson integral at the origin in the $i$--th variable therefore gives
$\mathcal{N}_\beta(E_i f)\leq\mathcal{N}_\beta f$ for $i=1,2$.
Together with \eqref{eq:blocks}, this allows us to apply
Theorem~\ref{prop:forward} to the individual components and obtain
\[
\nm{\area f}pZ \lesssim_p \nm{\mathcal{N}_\beta f}pZ.
\]
The same argument with $g=(g-E_i g)+E_i g$ gives both inequalities on
$X_i$. Lemma~\ref{lem:radial} completes the proof for smooth functions.

The equivalent quasi-norms give the same completion. By Remark~\ref{re1},
the Poisson integrals of a Cauchy sequence $f_j$ and their derivatives
converge locally uniformly to those of its distributional limit $f$.
As in that remark, Fatou's lemma applied to differences gives
\[
 \nm{T(f_j-f)}pZ^p\leq\liminf_{m\to\infty}
 \nm{T(f_j-f_m)}pZ^p\longrightarrow0
 \qquad(T=\mathcal N_\beta,\ \area).
\]
The same argument applies on each sphere.
\end{proof}

We turn to the proof of Theorem~\ref{thm:fixed}. We first establish the following lemma. 
\begin{lem}\label{lem:aperture}
For $\theta=(\theta_1,\theta_2)\in(0,\pi/2)^2$, define
\[
(S_\theta F(x))^2=\iint_{\Gamma_{\theta_1}(x_1)\times\Gamma_{\theta_2}(x_2)}
|F(z_1,z_2)|^2
\delta_1^{2-d_1}\delta_2^{2-d_2}\dd z_1\dd z_2,
\]
where $\delta_i=1-|z_i|$. For any fixed
$\eta,\alpha\in(0,\pi/2)^2$ and every $\lambda>0$, we have
\[
\Phi_\lambda(S_\eta F)\lesssim \Phi_\lambda(S_\alpha F).
\]
The same conclusion holds in the one-parameter case and for cylindrical cones with shadows $B(y_i,b_it_i)$ and corresponding weights $t_i/\sigma_i(B(y_i,b_it_i))$.
\end{lem}
\begin{proof}
For any measurable $E\subset Z$, put
$G_E=\{M_1M_2\one_{E^c}\leq\delta\}$, where $\delta>0$ is small.
Chebyshev's inequality and the $L^2(Z)$ bounds for $M_i$ give
$\mu(G_E^c)\lesssim\delta^{-2}\mu(E^c)$.
If $W\subset R$, where $R$ is a product of geodesic balls centered at
$x\in G_E$ and $\mu(R)\leq C\mu(W)$, then
\begin{equation}\label{eq:shadow-density}
 \frac{\mu(E^c\cap W)}{\mu(W)}
 \leq C\,\frac{\mu(E^c\cap R)}{\mu(R)}
 \leq C M_1M_2\one_{E^c}(x)\leq C\delta .
\end{equation}
Take $E=\{S_\alpha F\leq\lambda\}$. If $x\in G_E\cap W_\eta(z)$,
the estimates \eqref{eq.13} give $W_\alpha(z)\subset R=\prod_i B(x_i,C'\delta_i)$
and $\mu(R)\asymp\mu(W_\alpha(z))\asymp\mu(W_\eta(z))$.
By \eqref{eq:shadow-density}, for sufficiently small $\delta$,
$\mu(E\cap W_\alpha(z))\geq\mu(W_\alpha(z))/2$. Hence in all cases
\[
 \frac{\mu(G_E\cap W_\eta(z))}{\mu(W_\eta(z))}
 \leq 2\,\frac{\mu(E\cap W_\alpha(z))}{\mu(W_\alpha(z))},
\]
and $\mu(G\cap W_\eta(z))\lesssim \mu(E\cap W_\alpha(z))$. Consequently, by Tonelli's theorem, 
\[
 \int_{G_E}(S_\eta F)^2\dd\mu
 =\int_{B^{d_1}\times B^{d_2}} |F(z)|^2\mu(G_E\cap W_\eta(z))
 \prod_{i=1}^2\delta_i^{2-d_i}\dd z_i
 \lesssim\int_E(S_\alpha F)^2\dd\mu .
\]
Adding $\lambda^2\mu(G_E^c)$ to the upper bound gives
$\Phi_\lambda(S_\eta F)\lesssim\Phi_\lambda(S_\alpha F)$.
For cylindrical cones the same density argument applies by doubling,
and the normalized weights give the ratios of shadow measures directly.
The one-parameter proof uses only one maximal operator.
\end{proof}

Let $L_i=-\Delta_{X_i}$, $\gamma_i=(d_i-2)/2$, and set
\[
A_i=(L_i+\gamma_i^2)^{1/2},\qquad D_i=A_i-\gamma_i,\qquad C_t^{(i)}=e^{-tD_i}.
\]
On the space $\mathcal{H}_{i,k}$ of spherical harmonics of degree $k$, $L_i$ has eigenvalue $k(k+d_i-2)$ and $D_i$ has eigenvalue $k$. Thus $C_t^{(i)}g(x_i)=\mathcal{P}_{e^{-t}x_i}g$. 

We first work in the one-parameter case. For simplicity, we write $X=S^{d-1}$,
$L=-\Delta_X$, $\gamma=(d-2)/2$, and $A=(L+\gamma^2)^{1/2}$. By rotational invariance, the measure of a geodesic ball depends only on its radius. We write $V(r)=\sigma(B(x,r))\asymp\min\{r^{d-1},1\}$. Fix a sufficiently small $\eps>0$ and choose a nonzero, real-valued, even Schwartz function $h$ on $\mathbb{R}$ such that $\supp\widehat{h}\subset(-\eps/2,\eps/2)$. Set
\[
\psi(v)=v^2h(v)^2,\qquad
\mathcal{Q}_r=\psi(rA),\qquad
c_\psi=\int_0^\infty\psi(v)e^{-v}\dd v>0.
\]
Then $\psi$ is an even Schwartz function satisfying $\supp\widehat{\psi}\subset\supp(\widehat{h}*\widehat{h})\subset[-\eps,\eps]$. Moreover, by the spectral theorem, 
\[
\mathcal{Q}_r=r^2A^2h(rA)^2.
\]

We record two properties of the integral kernel $K_{\mathcal{Q}_r}$
that will be used repeatedly below. For all nonnegative integers $a,b,j$, we have
\begin{equation}\label{eq:kernel}
	\begin{aligned}
		\supp K_{\mathcal{Q}_r}
		&\subset\{(x,y)\in X\times X:\dist(x,y)\leq\eps r\},
		\qquad r>0,\\
		|\nabla_x^a\nabla_y^b\partial_r^j K_{\mathcal{Q}_r}(x,y)|
		&\lesssim_{a,b,j}r^{1-d-a-b-j},
		\qquad 0<r\leq1.
	\end{aligned}
\end{equation}
Since $\psi$ is even, Fourier inversion gives
\[
 \mathcal Q_r=\frac{1}{2\pi}\int_{-\eps}^{\eps}
 \widehat\psi(\tau)\cos(r\tau A)\dd\tau .
\]
The support assertion in \eqref{eq:kernel} follows from finite
propagation speed for the wave equation associated with $L+\gamma^2$
\cite{r24}.
The second assertion follows from the standard kernel estimates
for smooth spectral multipliers on compact Riemannian manifolds
\cite{r24,r25}. Indeed, for each $j\geq0$, writing
$\psi_j(v)=v^j\psi^{(j)}(v)$, we have
\[
\partial_r^j\mathcal{Q}_r=r^{-j}\psi_j(rA),
\]
where $\psi_j$ is again an even Schwartz function.
For $r\geq1$, the spectral gap on the orthogonal complement
of $\ker A$, together with the rapid decay of $\psi$ and the
polynomial growth of the spherical harmonic projection kernels
and their derivatives, yields
\[
|\nabla_x^a\nabla_y^b\partial_r^jK_{\mathcal{Q}_r}(x,y)|
\lesssim_{a,b,j,N}r^{-N}
\]
for every $N>0$. The possible contribution of the zero
eigenvalue vanishes since $\psi(0)=0$.

We next construct a family of smooth local averaging operators.
Fix $S>1$ and choose a nonnegative function
$\chi\in C_0^\infty(\mathbb{R})$ such that
$\chi(u)=1$ for $0\leq u\leq1/4$ and
$\chi(u)=0$ for $u\geq1$. Set $\kappa=\eps/\pi$.
For $0<s\leq S$ let $J_s$ have kernel
\[
 K_{J_s}(x,y)=c_s^{-1}\chi\left(\frac{|x-y|^2}{\kappa^2s^2}\right),
 \qquad J_s1=1.
\]
where
\[
c_s=\int_X
\chi\left(\frac{|x-y|^2}{\kappa^2s^2}\right)
\dd\sigma(y).
\]
By rotational invariance, $c_s$ is independent
of $x$. Since $2\dist(x,y)/\pi\leq |x-y|\leq\dist(x,y)$, $\chi(\frac{|x-y|^2}{\kappa^2s^2})$
equals 1 for $\dist(x,y)\leq\kappa s/2$ and vanishes for
$\dist(x,y)\geq\eps s/2$. Hence $c_s\asymp V(s)$ by the doubling property of $\sigma$, and
\[
0\leq K_{J_s}(x,y)
\lesssim\frac{1}{V(s)}
\one_{\{\dist(x,y)\leq\eps s\}}.
\]
Furthermore, differentiating the kernel gives
\[
|\nabla_x^a\nabla_y^b K_{J_s}(x,y)|
\lesssim_{a,b,S}
\frac{s^{-a-b}}{V(s)}
\one_{\{\dist(x,y)\leq\eps s\}}
\]
for all nonnegative integers $a,b$ and $0<s\leq S$. Let $\mathscr{K}$ be a Hilbert space and set $\mathcal E_X=L^2(X\times(0,\infty),t\dd t\dd\sigma;\mathscr{K})$, equipped with the norm
\[
\|H\|_{\mathcal E_X}^2
=\int_0^\infty t\|H_t\|_{L^2(X;\mathscr{K})}^2\dd t,
\qquad H_t(x)=H(x,t).
\]
Initially, for finite spherical harmonic sums $H$ with smooth,
compactly supported time coefficients, define
\[
\mathcal{S}H=\int_0^\infty \mathcal{Q}_tH_t\dd t,
\qquad
\mathcal{T}_sH=\int_s^\infty \mathcal{Q}_{t-s}H_t\dd t, 
\]
and
\[
\mathcal{E}_sH=\mathcal{T}_sH-J_s\mathcal{S}H,\qquad 0<s\leq S.
\]
For general $H\in\mathcal E_X$ these operators are understood by
$L^2$ extension, as justified below.

\begin{lem}\label{lem:synth}
There exist nonnegative kernels $K_t(x,y)$, $t>0$, satisfying
\begin{equation}\label{eq.12}
\sup_{t>0,\,x\in X}\int_X K_t(x,y)\dd\sigma(y)
+\sup_{t>0,\,y\in X}\int_X K_t(x,y)\dd\sigma(x)<\infty, 
\end{equation}
such that, for every $H\in\mathcal E_X$,
\begin{align}
		\nm{\mathcal{S}H}2{X;\mathscr{K}}^2
		&\lesssim \|H\|_{\mathcal E_X}^2, \nonumber\\
		\sup_{0<s\leq S}|\mathcal{E}_sH(x)|^2
		&\lesssim \int_0^\infty\int_X tK_t(x,y)|H_t(y)|^2
		\dd\sigma(y)\dd t, \label{eq:syntherr}\\
		\nm{\sup_{0<s\leq S}|\mathcal{T}_sH|}2X
		&\lesssim \|H\|_{\mathcal E_X}. \nonumber
\end{align}
Here $|\cdot|$ denotes the norm in $\mathscr{K}$, and \eqref{eq:syntherr} holds for almost every $x\in X$. The kernels and the implied constants are independent of $\mathscr{K}$.
\end{lem}

\begin{proof}
We work first on the dense class of $\mathcal{E}_X$ specified above. By the spectral
theorem and $\psi(0)=0$,
\[
 \int_0^\infty\nm{\mathcal Q_t g}2{X;\mathscr{K}}^2\frac{\dd t}{t}
 \leq\nm{g}2{X;\mathscr{K}}^2
 \int_0^\infty|\psi(u)|^2\frac{\dd u}{u}.
\]
The last integral is finite. The bound for $\mathcal S$ now follows
by duality and Cauchy--Schwarz with weights $t$ and $1/t$.
For a sufficiently large fixed constant $C_0$, set
\[
a_r(x,y)=\frac{\one_{\{\dist(x,y)<C_0r\}}}{V(r)},
\qquad
a_rF(x)=\int_X a_r(x,y)F(y)\dd\sigma(y).
\]
By the doubling property of $\sigma$, the integrals of $a_r$ in either variable are uniformly bounded. Combining \eqref{eq:kernel} with the rapid decay of the kernel and its derivatives for $r\geq1$, we obtain, for all $r>0$,
\[
|K_{\mathcal{Q}_r}(x,y)|+r|\partial_r K_{\mathcal{Q}_r}(x,y)|+r|\nabla_x K_{\mathcal{Q}_r}(x,y)|\lesssim a_r(x,y).
\]
Moreover, since
\[
K_{J_s\mathcal{Q}_t}(x,y)=\int_X K_{J_s}(x,z)K_{\mathcal{Q}_t}(z,y)\dd\sigma(z),
\]
the support properties of the two kernels imply that
\[
\supp K_{J_s\mathcal{Q}_t}\subset\{(x,y)\in X\times X:\dist(x,y)\leq\eps(s+t)\}.
\]
Fix $0<s\leq S$. To exploit the cancellation between the two terms in $\mathcal{E}_sH$ when $t>2s$, we write
\begin{align*}
\mathcal{E}_sH&=\int_0^\infty\bigl(\one_{\{t>s\}}\mathcal{Q}_{t-s}-J_s\mathcal{Q}_t\bigr)H_t\dd t\\
&=-\int_0^{s/2}J_s\mathcal{Q}_tH_t\dd t+\int_{2s}^\infty(\mathcal{Q}_{t-s}-J_s\mathcal{Q}_t)H_t\dd t\\
&\quad-\int_{s/2}^{2s}J_s\mathcal{Q}_tH_t\dd t+\int_s^{2s}\mathcal{Q}_{t-s}H_t\dd t\\
&=:I_1+I_2+I_3+I_4.
\end{align*}
The four kernel estimates we need are
\begin{align*}
 |K_{J_s\mathcal Q_t}|&\lesssim_S (t/s)a_s &&(0<t<s/2),\\
 |K_{\mathcal Q_{t-s}}-K_{J_s\mathcal Q_t}|&\lesssim(s/t)a_t &&(t>2s),\\
 |K_{J_s\mathcal Q_t}|&\lesssim a_s &&(s/2\leq t\leq2s),\\
 |K_{\mathcal Q_{t-s}}|&\lesssim a_{t-s} &&(s<t<2s).
\end{align*}
For the first estimate, let $P_t$ be the kernel of $h(tA)^2$.
The multiplier bounds for $h^2$ give
$\sup_y\int_X|P_t(z,y)|\dd\sigma(z)\lesssim_S1$ for $0<t<S/2$.
Moving $A^2=-\Delta_X+\gamma^2$ onto the averaging kernel yields
\[
 |K_{J_s\mathcal Q_t}(x,y)|
 =t^2\left|\int_X(A_z^2K_{J_s}(x,z))P_t(z,y)\dd\sigma(z)\right|
 \lesssim_S (t/s)^2 V(s)^{-1}.
\]
The support bound gives the desired estimate. For $t>2s$, 
We decompose
\[
K_{\mathcal{Q}_{t-s}}-K_{J_s\mathcal{Q}_t}=(K_{\mathcal{Q}_{t-s}}-K_{\mathcal{Q}_t})+(K_{\mathcal{Q}_t}-K_{J_s\mathcal{Q}_t}).
\]
The time derivative bound controls the first difference by $Cs/(tV(t))$.
The same bound holds for the second difference by $J_s1=1$ and the
spatial gradient estimate, since the average is over distances at most
$\eps s$. Both kernels are supported where $\dist(x,y)\leq C_0t$.
The last two estimates follow directly from the size and support
bounds and the uniform $L^1$ bounds for $K_{\mathcal Q_t}$.
By Cauchy--Schwarz in space and time and the uniform integral bounds for $a_r$,
\begin{align*}
 |I_1(x)|^2&\lesssim_S\int_0^{s/2} t(t/s)a_s(|H_t|^2)(x)\dd t,\\
 |I_2(x)|^2&\lesssim\int_{2s}^\infty t(s/t)a_t(|H_t|^2)(x)\dd t,\\
 |I_3(x)|^2&\lesssim\int_{s/2}^{2s} t\,a_s(|H_t|^2)(x)\dd t .
\end{align*}
Indeed, the respective weights $t/s$, $s/t$ and $1$ have uniformly
bounded integrals against $\dd t/t$ on the indicated intervals.
For $I_4$, the scale $t-s$ approaches zero as $t\to s$. To compensate for the resulting singularity, fix $0<\zeta<1$. Since
\[
\int_s^{2s}\left(\frac{t-s}{t}\right)^{-\zeta}\frac{\dd t}{t}\lesssim_\zeta1,
\]
the weighted Cauchy--Schwarz inequality gives
	\begin{align*}
		|I_4(x)|^2
		\lesssim
		\left(\int_s^{2s}
		\bigl(a_{t-s}(|H_t|^2)(x)\bigr)^{1/2}\dd t\right)^2\lesssim_\zeta
		\int_s^{2s}t\left(\frac{t-s}{t}\right)^\zeta
		a_{t-s}(|H_t|^2)(x)\dd t.
	\end{align*}
	
We now dominate the four kernels appearing in the above estimates by a single kernel independent of $s$. Write $\rho=\dist(x,y)$ and $q=\rho/t$. For $x\neq y$, define
	\[
	K_t(x,y)=
	\begin{cases}
		t^{1-d}\bigl[(1+q)^{-d}
		+q^{\zeta+1-d}\one_{\{q<C_0\}}\bigr],
		&0<t\leq2S,\\
		1,&t>2S.
	\end{cases}
	\]
For definiteness, we set $K_t(x,x)=0$ for all $x\in X$. Suppose first that $0<t\leq2S$. Since $V(r)\asymp_S r^{d-1}$ for $0<r\leq2S$, the kernel appearing in the estimate for $I_1$ satisfies
\begin{align*}
\frac{t}{s}a_s(x,y)\lesssim_S t^{1-d}\left(\frac{s}{t}\right)^{-d}\one_{\{q<C_0s/t\}}\lesssim t^{1-d}(1+q)^{-d},
\end{align*}
Here $s/t>2$ and $q<C_0s/t$ on the support of $a_s$.
For $I_2$ and $I_3$ the kernels are bounded by
$C_S t^{1-d}\one_{\{q<2C_0\}}$, which is also controlled by $K_t$.
For $I_4$, put $u=(t-s)/t$. Since $0<u<1/2$, we have
\begin{align*}
\left(\frac{t-s}{t}\right)^\zeta a_{t-s}(x,y)\lesssim_S t^{1-d}u^{\zeta+1-d}\one_{\{q<C_0u\}}\lesssim t^{1-d}q^{\zeta+1-d}\one_{\{q<C_0\}},
\end{align*}
where the last inequality follows from $\zeta+1-d<0$ and $u>q/C_0$ on the support of the kernel. If $t>2S$, then $t>2s$ for every $0<s\leq S$. Hence only $I_2$ contributes, and
	\[
	\frac{s}{t}a_t(x,y)
	\lesssim\frac{s}{tV(t)}\lesssim1.
	\]
	Combining the above estimates and taking the supremum over
	$0<s\leq S$, we obtain
	\[
	\sup_{0<s\leq S}|\mathcal{E}_sH(x)|^2
	\lesssim
	\int_0^\infty\int_X
	tK_t(x,y)|H_t(y)|^2\dd\sigma(y)\dd t,
	\]
which proves \eqref{eq:syntherr}. It remains to verify the uniform integral bounds in \eqref{eq.12}. For $0<t\leq2S$, using geodesic polar coordinates, we obtain
\begin{align*}
\int_X K_t(x,y)\dd\sigma(y)\lesssim\int_0^\infty\frac{q^{d-2}}{(1+q)^d}\dd q+\int_0^{C_0}q^{\zeta-1}\dd q\lesssim_\zeta 1.
\end{align*}
The same bound holds in the other variable by symmetry. For $t>2S$
both integrals equal 1. Thus $K_t$ satisfies \eqref{eq.12}.
Integrating \eqref{eq:syntherr} and using Tonelli's theorem gives
$\nm{\sup_{0<s\leq S}|\mathcal E_sH|}2X\lesssim_S\|H\|_{\mathcal E_X}$.
Since $|J_sg|\lesssim M(|g|)$ for the Hardy--Littlewood maximal operator $M$,
the bound for $\mathcal T_s$ follows from that for $\mathcal S$ and
the $L^2(X)$ boundedness of $M$.

For general $H$, choose approximants $H_j$ from the dense class with
$\sum_j\|H_j-H\|_{\mathcal E_X}<\infty$ and apply the maximal
bounds to $H_{j+1}-H_j$.
The outputs then converge uniformly in $s$ for almost every $x$ and
give representatives continuous in $s>0$ on the stated interval.
By \eqref{eq.12}, the right-hand side of \eqref{eq:syntherr} converges
in $L^1(X)$, so a subsequence gives the pointwise bound as well.
\end{proof}

We next derive a reproducing formula for the Poisson integral and extend the maximal estimate in Lemma~\ref{lem:synth} to all positive times. Let $g\in L^2(X)$ satisfy $\int_X g\dd\sigma=0$, and let $u$ be its Poisson integral to $B^d$. Making the change of variables $r=e^{-t}$, we set
\[
U(x,t)=u(e^{-t}x)=C_tg(x),
\qquad
v(x,t)=e^{-\gamma t}U(x,t)=e^{-tA}g(x).
\]
For each eigenvalue $a=k+\gamma$ with $k\geq1$, we have
\[
 \int_s^\infty\psi((t-s)a)(-a)e^{-ta}\dd t=-c_\psi e^{-sa},
 \qquad \int_0^\infty ta^2e^{-2ta}\dd t=\tfrac14 .
\]
Since $g$ has mean zero, the spectral theorem gives
\[
v(\cdot,s)=-c_\psi^{-1}\mathcal{T}_s(\partial_t v),
\qquad
\int_0^\infty t\nm{\partial_t v(\cdot,t)}2X^2\dd t
=\frac14\nm{g}2X^2.
\]

For $H\in\mathcal E_X$, define
\begin{equation}\label{eq:alltime}
	\mathcal U_sH=
	\begin{cases}
		e^{\gamma s}\mathcal{T}_sH,
		&0<s\leq S,\\
		C_{s-S}\bigl(e^{\gamma S}\mathcal{T}_SH\bigr),
		&s>S.
	\end{cases}
\end{equation}
By the semigroup identity $U(\cdot,s)=C_{s-S}U(\cdot,S)$ for $s>S$,
\[
 U(\cdot,s)=-c_\psi^{-1}\mathcal U_s(\partial_t v),\qquad s>0 .
\]
Set $F=\sup_{0<s\leq S}|\mathcal T_s H|$. The Poisson maximal bound
$\sup_{r>0}|C_rg|\lesssim M(|g|)$ and \eqref{eq:alltime} give
$\sup_{s>0}|\mathcal U_s H|\lesssim_S F+M(F)$. Hence Lemma~\ref{lem:synth} implies
\[
\nm{\sup_{s>0}|\mathcal U_sH|}2X
\lesssim_S \nm{F}2X
\lesssim_S\|H\|_{\mathcal E_X}.
\]
The same argument applies to $\mathscr{K}$-valued functions, with constants independent of the Hilbert space $\mathscr{K}$. We now extend the preceding one-parameter maximal estimate to the product space. 

\begin{lem}\label{lem:productsynth}
Let $\mathscr{K}$ be a Hilbert space and define  $\mathcal{E}_Z$ by
	\[
	\mathcal E_{Z}
	=L^2\bigl(Z\times(0,\infty)^2,
	t_1t_2\dd t_1\dd t_2\dd\mu;\mathscr{K}\bigr).
	\]
Then, for every $H\in\mathcal E_{Z}$, we have
	\[
	\nm{\sup_{s_1,s_2>0}
		|\mathcal U_{1,s_1}\mathcal U_{2,s_2}H|}2Z
	\lesssim \|H\|_{\mathcal E_{Z}},
	\]
where the implied constant is independent of $\mathscr{K}$.
\end{lem}

\begin{proof}
It suffices to work with finite sums of tensor products from the
dense classes in Lemma~\ref{lem:synth}. We consider the cases $0<s_1\leq S$ and $s_1>S$ separately
and apply the one-parameter maximal estimate in the second
variable over the entire range $s_2>0$. Write
\[
 \mathcal U_2^*G=\sup_{s_2>0}|\mathcal U_{2,s_2}G|,\qquad
 F=\sup_{0<s_1\leq S,\,s_2>0}|\mathcal U_{1,s_1}\mathcal U_{2,s_2}H|.
\]
Since $\mathcal T_{1,s_1}=J_{1,s_1}\mathcal S_1+\mathcal E_{1,s_1}$,
operators in different variables commute, and $J_{1,s_1}$ is positive,
\eqref{eq:syntherr} gives
\begin{align*}
 F(x)&\lesssim_S M_1\bigl(\mathcal U_2^*(\mathcal S_1 H)\bigr)(x)\\
 &\quad+\left(\int_0^\infty\int_{X_1}
 t_1K_{1,t_1}(x_1,y_1)
 \bigl[\mathcal U_2^*(H_{t_1,\cdot})(y_1,x_2)\bigr]^2
 \dd\sigma_1(y_1)\dd t_1\right)^{1/2}.
\end{align*}
Here we have used the nonnegativity of $K_{1,t_1}(x_1,y_1)$
to take the supremum over $s_2>0$ inside the integral
in \eqref{eq:syntherr}. By the $L^2$ bounds for $M_1$ and $\mathcal U_2^*$
and the estimate in Lemma~\ref{lem:synth} for $\mathcal S_1$, the first term has
$L^2(Z)$ norm at most $C_S\|H\|_{\mathcal E_Z}$. By \eqref{eq.12}
and Tonelli's theorem, the squared norm of the second is bounded by
\[
 C\int_0^\infty t_1\nm{\mathcal U_2^*(H_{t_1,\cdot})}2Z^2\dd t_1
 \lesssim_S\|H\|_{\mathcal E_Z}^2 .
\]
For $s_1>S$ the Poisson maximal estimate in the first variable gives
\[
 \sup_{s_1>S,\,s_2>0}|\mathcal U_{1,s_1}\mathcal U_{2,s_2}H|
 \leq\sup_{r>0} C_r^{(1)}F\lesssim M_1 F .
\]
The result follows by the $L^2(Z)$ boundedness of $M_1$ and the
same density argument as in Lemma~\ref{lem:synth}.
\end{proof}

\begin{lem}\label{lem:shift}
Let $0<\alpha<\pi/2$ and choose $b>0$ sufficiently small, depending on $\alpha$. Then, for every mean-zero, $\mathscr{K}$-valued finite spherical harmonic sum $g$ on $X$, we have
	\begin{equation}\label{eq:shift}
		B_b g(x)^2
		:=\int_0^\infty\int_{B(x,bt)}
		|\partial_t(e^{-tA}g)(y)|^2
		\frac{t\dd\sigma(y)\dd t}{V(bt)}
		\lesssim \mathcal{A}_\alpha g(x)^2,
	\end{equation}
where the implied constant is independent of $\mathscr{K}$. Moreover, for $\alpha=(\alpha_1,\alpha_2)\in(0,\pi/2)^2$, choose $b=(b_1,b_2)$ as above in each variable. Let $f$ be a finite sum of products of spherical harmonics on $Z$ satisfying $E_1f=E_2f=0$, and set
	\[
	v(y,t)=e^{-t_1A_1}e^{-t_2A_2}f(y),
	\qquad y=(y_1,y_2),\quad t=(t_1,t_2).
	\]
Then
\begin{align*}
B_bf(x)^2:=\int_0^\infty\int_0^\infty\int_{B(x_1,b_1t_1)\times B(x_2,b_2t_2)}|\partial_{t_1}\partial_{t_2}v(y,t)|^2\prod_{i=1}^2\frac{t_i\dd\sigma_i(y_i)\dd t_i}{V_i(b_it_i)}\lesssim \mathcal{A}_\alpha f(x)^2,
\end{align*}
where $V_i(r)=\sigma_i(B(x_i,r))$.
\end{lem}

\begin{proof}
We first prove the one-parameter estimate. Let $u$ be the Poisson integral of $g$ to $B^d$ and recall that
	\[
	U(y,t)=u(e^{-t}y),\qquad
	v(y,t)=e^{-tA}g(y)=e^{-\gamma t}U(y,t).
	\]
	Since
	\[
	\partial_tv(y,t)
	=e^{-\gamma t}\bigl(\partial_tU(y,t)-\gamma U(y,t)\bigr),
	\]
we estimate the two terms separately. Fix $x\in X$ and choose
$0<\eta<\alpha$ and $0<b<\sin\eta$. We first record a useful consequence
of the cone geometry (see also~\cite[Lemma~2.2(b)]{r17} for the
scalar case). For any Hilbert-valued harmonic function $w$ on $B^d$,
\begin{equation}\label{eq:inner-gradient}
 \delta(z)|\nabla w(z)|
 \lesssim_{\eta,\alpha}
 \left(\int_{\Gamma_\alpha(x)}|\nabla w(\xi)|^2
 \delta(\xi)^{2-d}\dd\xi\right)^{1/2},
 \qquad z\in\Gamma_\eta(x).
\end{equation}
Indeed, writing $z=(1-\tau)x+\tau a$ with $|a|<\sin\eta$ gives
$\tau\geq\delta(z)/(1+\sin\eta)$ and
$B(z,\tau(\sin\alpha-\sin\eta))\subset\Gamma_\alpha(x)$.
For sufficiently small $c>0$ we thus have
$B(z,c\delta(z))\subset\Gamma_\alpha(x)$, with $\delta(\xi)\asymp\delta(z)$
on this ball. Applying the mean-value inequality to the subharmonic function
$|\nabla w|^2$ on this ball proves \eqref{eq:inner-gradient}.

For $y\in B(x,bt)$ and $r=e^{-t}$, we have
	\[
	|ry-rx|
	\leq r\dist(x,y)
	<brt
	\leq b(1-r),
	\]
where the last inequality follows from $t\leq e^t-1$. Consequently, $e^{-t}y\in\Gamma_\eta(x)\subset\Gamma_\alpha(x)$ whenever $\dist(x,y)<bt$. Writing $z=ry$ with $r=e^{-t}$, we have $\partial_tU(y,t)=-r\partial_ru(ry)$ and
	\[
	|\nabla u(ry)|^2
	=|\partial_ru(ry)|^2+r^{-2}|\nabla_XU(y,t)|^2
	=r^{-2}\bigl(|\partial_tU(y,t)|^2
	+|\nabla_XU(y,t)|^2\bigr).
	\]
Thus, under the change of variables $z=e^{-t}y$,
\begin{align*}
|\nabla u(z)|^2(1-|z|)^{2-d}\dd z
		&=c_d r^{d-2}(1-r)^{2-d}
		\bigl(|\partial_tU(y,t)|^2
		+|\nabla_XU(y,t)|^2\bigr)\dd\sigma(y)\dd t\\
		&=c_d(e^t-1)^{2-d}
		\bigl(|\partial_tU(y,t)|^2
		+|\nabla_XU(y,t)|^2\bigr)\dd\sigma(y)\dd t.
\end{align*}
Since $e^t-1\asymp t$ and $V(bt)\asymp_b t^{d-1}$ for $0<t\leq1$, we have $t/{V(bt)}\asymp_b t^{2-d}\asymp(e^t-1)^{2-d}$. Combining this with the inclusion established above, we obtain
	\begin{align*}
		\int_0^1\int_{B(x,bt)}
		|\partial_tU(y,t)|^2
		\frac{t\dd\sigma(y)\dd t}{V(bt)}\lesssim
		\int_{\Gamma_\alpha(x)}
		|\nabla u(z)|^2(1-|z|)^{2-d}\dd z
		=\mathcal{A}_\alpha g(x)^2.
	\end{align*}
For the zeroth-order term, observe that the whole segment from
$0$ to $e^{-t}y$ lies in $\Gamma_\eta(x)$ by convexity. Since $u(0)=0$,
\eqref{eq:inner-gradient} gives
\[
 |U(y,t)|\leq\int_0^{e^{-t}}|\nabla u(\rho y)|\dd\rho
 \lesssim\mathcal A_\alpha g(x)\log\frac{1}{1-e^{-t}}.
\]
This suffices because the cap averages have mass one and
$\int_0^\infty t\log^2(1/(1-e^{-t}))\dd t<\infty$.
For $t\geq1$, \eqref{eq:inner-gradient} also gives
\[
 |\partial_t U(y,t)|\leq e^{-t}|\nabla u(e^{-t}y)|
 \lesssim e^{-t}\mathcal A_\alpha g(x).
\]
Since $\gamma\geq0$, these bounds prove \eqref{eq:shift} uniformly
in $\mathscr{K}$.

We now apply \eqref{eq:shift} successively in the two variables.
Let $u$ be the product Poisson integral of $f$ and
write $v(y,t)=e^{-t_1A_1}e^{-t_2A_2}f(y)$. For fixed $x_i\in X_i$, introduce the measures
	\[
	\dd\nu_i(y_i,t_i)
	=\one_{\{\dist(x_i,y_i)<b_it_i\}}
	\frac{t_i\dd\sigma_i(y_i)\dd t_i}{V_i(b_it_i)},
	\qquad i=1,2.
	\]
	Since $E_1f=0$, applying \eqref{eq:shift} in the first variable
	and using Tonelli's theorem, we obtain
	\begin{align*}
		B_bf(x)^2
		&=\iint
		|\partial_{t_1}\partial_{t_2}v(y,t)|^2
		\dd\nu_1(y_1,t_1)\dd\nu_2(y_2,t_2)\\
		&\lesssim
		\int_{\Gamma_{\alpha_1}(x_1)}
		\int
		\left|
		\partial_{t_2}e^{-t_2A_2}
		\bigl(\nabla_1\mathcal{P}_{z_1}^{(1)}f\bigr)(y_2)
		\right|^2
		\dd\nu_2(y_2,t_2)\,
		\delta_1^{2-d_1}\dd z_1,
	\end{align*}
Here $\mathcal P_{z_1}^{(1)}$ denotes Poisson integral in the first
variable. The function $\nabla_1\mathcal P_{z_1}^{(1)} f$ has mean zero
in the second variable because $E_2 f=0$. Applying the Hilbert-valued
estimate in that variable gives
\begin{align*}
B_bf(x)^2\lesssim\int_{\Gamma_{\alpha_1}(x_1)}\int_{\Gamma_{\alpha_2}(x_2)}|\nabla_1\nabla_2u(z_1,z_2)|^2\prod_{i=1}^2\delta_i^{2-d_i}\dd z_i=\mathcal{A}_\alpha f(x)^2. 
\end{align*}
This completes the proof.
\end{proof}

Fix $b_i$ as in Lemma~\ref{lem:shift} and take $S>1$ so large that
$b_iS>\pi$ for $i=1,2$. For measurable $E\subset Z$, let
$G_E=\{M_1M_2\one_{E^c}\leq\delta\}$ as in Lemma~\ref{lem:aperture}, and put
\[
 W_b(y,t)=\prod_{i=1}^2 B(y_i,b_it_i),\qquad
 \rho_E(y,t)=\frac{\mu(E\cap W_b(y,t))}{\mu(W_b(y,t))}.
\]
Suppose that $x\in G_E$ and $\dist(x_i,y_i)<\eps t_i$ whenever $t_i<S$.
For such $i$, the geodesic ball $B(y_i,b_it_i)$ lies in the comparable geodesic ball
$B(x_i,(b_i+\eps)t_i)$. For $t_i\geq S$ it equals $X_i$.
Thus \eqref{eq:shadow-density} gives $1-\rho_E(y,t)\leq C\delta$.
Fix $\delta$ small enough that $\rho_E(y,t)\geq1/2$ under these conditions.

Combining the preceding density estimate with the reproducing formula and the maximal estimate, we obtain the following local $L^2$ estimate for the radial maximal function.

\begin{prop}\label{prop:local}
	Let $E\subset Z$ be a measurable set and let $f\in L^2(Z)$
	satisfy $E_1f=E_2f=0$. Then
	\begin{equation}\label{eq:local}
		\int_{G_E}(\mathcal{R}f)^2\dd\mu
		\lesssim\int_E(B_bf)^2\dd\mu
		\lesssim\int_E(\mathcal{A}_\alpha f)^2\dd\mu.
	\end{equation}
	The corresponding one-parameter estimate holds for mean-zero
	functions in $L^2(X;\mathscr{K})$, with constants independent
	of the Hilbert space $\mathscr{K}$.
\end{prop}

\begin{proof}
We first assume that $f$ is a finite sum of products of spherical harmonics on $Z$ satisfying $E_1f=E_2f=0$. Let $u$ be the product Poisson integral of $f$ and set
	\[
	U(x,s)=u(e^{-s_1}x_1,e^{-s_2}x_2),
	\qquad
	v(y,t)=e^{-t_1A_1}e^{-t_2A_2}f(y).
	\]
Set $H=\one_{\{\rho_E\geq1/2\}}\partial_{t_1}\partial_{t_2}v$.
By $\one_{\{\rho_E\geq1/2\}}\leq2\rho_E$ and Tonelli's theorem,
\[
 \|H\|_{\mathcal E_Z}^2
 \leq 2\int_{(0,\infty)^2}\int_Z t_1t_2
 |\partial_{t_1}\partial_{t_2}v(y,t)|^2\rho_E(y,t)
 \dd\mu(y)\dd t_1\dd t_2
 =2\int_E(B_b f)^2\dd\mu .
\]
Here we used $x\in W_b(y,t)$ if and only if $y\in W_b(x,t)$ and
$\mu(W_b(y,t))=\prod_i V_i(b_it_i)$.

We now show that, for almost every $x\in G_E$, the reproducing
formula for $U(x,s)$ remains valid when the integration is
restricted to the region $\{\rho_E\geq 1/2\}$. Applying the one-parameter formula in each variable gives
	\[
	U(\cdot,s)
	=(c_{\psi_1}c_{\psi_2})^{-1}
	\mathcal U_{1,s_1}\mathcal U_{2,s_2}
	(\partial_{t_1}\partial_{t_2}v),
	\qquad s_1,s_2>0.
	\]
Fix $x\in G_E$. When $s_i\leq S$, the support property in
\eqref{eq:kernel} restricts the integral to $t_i>s_i$ and
$\dist(x_i,y_i)\leq\eps(t_i-s_i)<\eps t_i$.
When $s_i>S$, formula \eqref{eq:alltime} involves only $t_i>S$.
The corresponding geodesic ball $B(y_i,b_it_i)$ is then all of $X_i$, so the final Poisson
average creates no further restriction. The density estimate therefore
gives $\rho_E\geq1/2$ throughout the region of integration. Hence
\[
 U(x,s)=(c_{\psi_1}c_{\psi_2})^{-1}
 \mathcal U_{1,s_1}\mathcal U_{2,s_2}H(x)
\]
for almost every $x\in G_E$ and each fixed $s_1,s_2>0$.  Taking the supremum over $s_1,s_2$ gives
\[
\mathcal{R}f(x)
=\sup_{s_1,s_2>0}|U(x,s)|
\lesssim
\sup_{s_1,s_2>0}
|\mathcal U_{1,s_1}\mathcal U_{2,s_2}H(x)|,
\qquad x\in G_E.
\]
It now follows from Lemma~\ref{lem:productsynth}, the estimate for $\|H\|_{\mathcal E_Z}$ obtained above, and Lemma~\ref{lem:shift} that
\begin{align*}
	\int_{G_E}(\mathcal{R}f)^2\dd\mu\lesssim\nm{\sup_{s_1,s_2>0}|\mathcal U_{1,s_1}\mathcal U_{2,s_2}H|}2Z^2\lesssim\|H\|_{\mathcal E_Z}^2\lesssim\int_E(B_bf)^2\dd\mu\lesssim\int_E(\mathcal{A}_\alpha f)^2\dd\mu.
\end{align*}
This proves \eqref{eq:local} for finite spherical harmonic sums. The one-parameter case follows from the same argument using the maximal estimate following \eqref{eq:alltime}. The extension to general $L^2$ functions by approximation is justified below.
\end{proof}

\begin{proof}[Proof of Theorem~\ref{thm:fixed}]
We first assume that $f$ is a finite sum of products of spherical harmonics on $Z$ satisfying $E_1f=E_2f=0$. Fix $\lambda>0$ and set
	\[
	E=\{x\in Z:\mathcal{A}_\alpha f(x)\leq\lambda\}.
	\]
	By Proposition~\ref{prop:local} and the estimate
	$\mu(G_E^c)\lesssim\mu(E^c)$, we obtain
\begin{equation}\label{eq:radfixed}
		\Phi_\lambda(\mathcal{R}f)
		\lesssim\Phi_\lambda(\mathcal{A}_\alpha f).
\end{equation}
The same argument gives the corresponding one-parameter estimate for mean-zero Hilbert-valued finite spherical harmonic sums. To compare radial and non-tangential values, let $w$ be a
$\mathscr{K}$-valued harmonic function on $B^d$. For
$0<\beta<\eta<\pi/2$, $z\in\Gamma_\beta(x)$ and $r=|z|$, we have
	\begin{equation}\label{eq:osc}
		|w(z)-w(rx)|
		\lesssim
		\left(
		\int_{\Gamma_\eta(x)}
		|\nabla w(\xi)|^2(1-|\xi|)^{2-d}\dd\xi
		\right)^{1/2}.
	\end{equation}
Indeed, since $\Gamma_\beta(x)$ is convex, the line segment
$[rx,z]$ is contained in $\Gamma_\beta(x)$. Moreover,
\[
|z-rx|\leq |z-x|+1-r\lesssim_\beta 1-r,
\]
and, for every $\xi\in[rx,z]$, we have $|\xi|\leq r$,
so that $\delta(\xi)\geq1-r$. Applying
\eqref{eq:inner-gradient} with $\beta$ and $\eta$,
we obtain
\begin{align*}
	|w(z)-w(rx)|
	\leq |z-rx|\sup_{\xi\in[rx,z]}|\nabla w(\xi)|\lesssim
	\left(\int_{\Gamma_\eta(x)}
	|\nabla w(\xi)|^2(1-|\xi|)^{2-d}\dd\xi\right)^{1/2},
\end{align*}
which proves \eqref{eq:osc}. For a mean-zero $\mathscr{K}$-valued finite spherical harmonic sum $g$, applying \eqref{eq:osc} to its Poisson integral yields
$\mathcal N_\beta g\leq\mathcal R g+C\mathcal A_\eta g$.
By the one-parameter version of
\eqref{eq:radfixed} and Lemma~\ref{lem:aperture},
\[
 \Phi_\lambda(\mathcal N_\beta g)
 \lesssim\Phi_\lambda(\mathcal R g)+\Phi_\lambda(\mathcal A_\eta g)
 \lesssim\Phi_\lambda(\mathcal A_\alpha g)
\]
uniformly in $\mathscr{K}$.

Returning to $Z$, let $u$ be the product Poisson integral of $f$ and choose
	$\beta_i<\eta_i<\pi/2$ for $i=1,2$. Set
	$\eta=(\eta_1,\eta_2)$ and define
	\begin{align*}
		Q_1(x)
		&=\sup_{z_1\in\Gamma_{\beta_1}(x_1)}
		\left(
		\int_{\Gamma_{\eta_2}(x_2)}
		|\nabla_2u(z_1,z_2)|^2
		\delta_2^{2-d_2}\dd z_2
		\right)^{1/2},\\
		Q_2(x)
		&=\sup_{z_2\in\Gamma_{\beta_2}(x_2)}
		\left(
		\int_{\Gamma_{\eta_1}(x_1)}
		|\nabla_1u(z_1,z_2)|^2
		\delta_1^{2-d_1}\dd z_1
		\right)^{1/2}.
	\end{align*}
To estimate $Q_1$, fix $x_2\in X_2$ and consider the Hilbert space
	\[
	\mathscr{K}_{x_2}
	=L^2\bigl(\Gamma_{\eta_2}(x_2),
	\delta_2^{2-d_2}\dd z_2;\mathbb{C}^{d_2}\bigr).
	\]
The function $w(z_1)=\nabla_2u(z_1,\cdot)$ is the Poisson integral of a finite $\mathscr{K}_{x_2}$-valued spherical harmonic sum. Since $E_1f=0$, we have $u(0,z_2)=0$ and hence $w(0)=0$. Its non-tangential maximal function is $Q_1(\cdot,x_2)$ and, by Tonelli's theorem, its area integral is $\mathcal A_\eta f(\cdot,x_2)$. Applying the one-parameter estimate and integrating in $x_2$ gives
$\Phi_\lambda(Q_1)\lesssim\Phi_\lambda(\mathcal A_\eta f)$.
Interchanging the factors and using $E_2f=0$ gives the same bound for
$Q_2$. Thus Lemma~\ref{lem:aperture} yields
	\[
	\Phi_\lambda(Q_1)+\Phi_\lambda(Q_2)
	\lesssim\Phi_\lambda(\mathcal{A}_\alpha f).
	\]
For $z_i\in\Gamma_{\beta_i}(x_i)$ let $r_i=|z_i|$.
Splitting the difference at $(r_1x_1,z_2)$ and applying \eqref{eq:osc}
in each variable, we find
\begin{align*}
 |u(z_1,z_2)-u(r_1x_1,r_2x_2)|
 &\leq |u(z_1,z_2)-u(r_1x_1,z_2)|+|u(r_1x_1,z_2)-u(r_1x_1,r_2x_2)|\\
 &\lesssim Q_2(x)+Q_1(x),
\end{align*}
since $r_1x_1\in\Gamma_{\beta_1}(x_1)$. Consequently,
\[
	\mathcal{N}_\beta f(x)
	\leq\mathcal{R}f(x)+C\bigl(Q_1(x)+Q_2(x)\bigr).
	\]
	Combining the elementary inequality for $\Theta_\lambda$
	with \eqref{eq:radfixed} and the preceding estimates for
	$Q_1$ and $Q_2$, we deduce that
	\begin{align*}
		\Phi_\lambda(\mathcal{N}_\beta f)
		\lesssim
		\Phi_\lambda(\mathcal{R}f)
		+\Phi_\lambda(Q_1)+\Phi_\lambda(Q_2)\lesssim\Phi_\lambda(\mathcal{A}_\alpha f).
	\end{align*}
This proves \eqref{eq:fixed} for finite sums. For  general $L^2(Z)$ function, we first establish the independent estimate
	\begin{equation}\label{eq:l2}
		\nm{\mathcal{N}_\beta h}2Z
		+\nm{\mathcal{A}_\alpha h}2Z
		\lesssim\nm{h}2Z,
		\qquad h\in L^2(Z).
	\end{equation}
	The standard estimates for the Poisson kernel give
	\[
	\mathcal{N}_\beta h(x)
	\lesssim M_1M_2(|h|)(x).
	\]
	Hence the estimate for $\mathcal{N}_\beta$ follows from the
$L^2$ boundedness of $M_1$ and $M_2$. For the area integral, first
take $h$ to be a finite harmonic sum with Poisson integral $u_h$.
Tonelli's theorem and the estimates \eqref{eq.13} give
\[
 \nm{\mathcal A_\alpha h}2Z^2\lesssim
 \int_{B^{d_1}\times B^{d_2}}|\nabla_1\nabla_2u_h(z)|^2
 \delta_1\delta_2\dd z_1\dd z_2 .
\]
Let $g$ be a finite sum of spherical harmonics on $X$, and $F$ be its Poisson integral on $B^d$. Green's identity applied to $|F|^2$ and $1-|z|^2$ gives
\[
 \int_{B^d}(1-|z|^2)|\nabla F(z)|^2\dd z
 = |S^{d-1}|\,\nm g2X^2-d\int_{B^d}|F(z)|^2\dd z\leq |S^{d-1}|\,\nm g2X^2,
\]
where $|S^{d-1}|$ denotes the unnormalized surface area.
Indeed, $\Delta |F|^2=2|\nabla F|^2$ and the outward normal derivative
of $1-|z|^2$ is $-2$ on $X$. Since $1-|z|\leq1-|z|^2$,
applying this bound in each variable proves the area estimate for
finite sums. Approximation and Fatou's lemma give \eqref{eq:l2} for
all $h\in L^2(Z)$, since the Poisson integrals and their derivatives
converge locally uniformly. The same proof works in one parameter
for Hilbert-valued functions, with constants independent of $\mathscr{K}$.

Now approximate $f$ in $L^2(Z)$ by finite harmonic projections $f_j$
preserving both cancellations. By sublinearity, \eqref{eq:l2} and
$\mathcal R\leq\mathcal N_\beta$, the radial maximal functions,
non-tangential maximal functions and area integrals converge in $L^2(Z)$.
Similarly, $B_bf_j\to B_bf$ in $L^2(Z)$. Indeed, setting
$h_j=f_j-f$ and
$v_j=e^{-t_1A_1}e^{-t_2A_2}h_j$, we obtain by Tonelli's
theorem and the normalization of the spherical averages that
\begin{align*}
	\nm{B_bh_j}2Z^2
	=\int_0^\infty\int_0^\infty t_1t_2
	\nm{\partial_{t_1}\partial_{t_2}v_j(\cdot,t)}2Z^2
	\dd t_1\dd t_2=\frac{1}{16}\nm{h_j}2Z^2
	\longrightarrow 0,
\end{align*}
where the second equality follows by applying the
one-parameter spectral identity in each variable.
This proves \eqref{eq:local} for each fixed measurable $E$.
Since $\Theta_\lambda$ is $2\lambda$-Lipschitz and $\mu(Z)=1$,
$|\Phi_\lambda(F)-\Phi_\lambda(G)|\leq2\lambda\nm{F-G}2Z$.
Thus \eqref{eq:fixed} passes to the limit as well. The one-parameter
assertions follow by the same approximation.
Finally,
\[
 \lambda^2\mu\{\mathcal N_\beta f>\lambda\}
 \leq\Phi_\lambda(\mathcal N_\beta f)
 \lesssim\lambda^2\mu\{\mathcal A_\alpha f>\lambda\}
 +\int_{\{\mathcal A_\alpha f\leq\lambda\}}(\mathcal A_\alpha f)^2\dd\mu ,
\]
which gives
	\[
\mu\{\mathcal{N}_\beta f>\lambda\}
\lesssim
\mu\{\mathcal{A}_\alpha f>\lambda\}
+\lambda^{-2}
\int_{\{\mathcal{A}_\alpha f\leq\lambda\}}
(\mathcal{A}_\alpha f)^2\,\dd\mu.
\]
\end{proof}

\section{Proof of the atomic decomposition theorems}\label{sec:atoms}
\hspace{4mm}
We first construct a truncated Calder\'on reproducing formula. 
We begin on $X=S^{d-1}$ and use the notation of Section~\ref{sec:ball}.
Fix $0<p\leq1$ and set
\[
 b_p=(d-1)(1/p-1),\qquad N=\lfloor b_p\rfloor,\qquad m=N+1.
\]
Let $\Pi$ be the orthogonal projection onto
$\mathscr{P}_N=\bigoplus_{k=0}^N\HH_k$ and set $H_N=I-\Pi$.
On $X_i$ we write $\Pi_i$ for the projection onto $\mathscr{P}_{i,N_i}$.
Fix $0<b<\min_i\sin\alpha_i$ and $0<c_Q<b/4$.
In this section, let $\psi$ be an even, nonnegative Schwartz function
with $\psi(0)>0$ and $\supp\widehat\psi\subset[-c_Q,c_Q]$. Define
\[
 \varphi(u)=u^{2m}\psi(u),\qquad
 \mathcal D_N(L)=\prod_{\ell=0}^N(L-\nu_\ell I),\qquad
 Q_t=t^{2m}\mathcal D_N(L)\psi(tA).
\]
Recall that $A$ and $L$ have eigenvalues $\mu_k=k+\gamma$ and
$\nu_k=k(k+d-2)$ on $\HH_k$, together with $\nu_k-\nu_\ell=\mu_k^2-\mu_\ell^2$, we have
\[
 Q_t|_{\HH_k}=
 \begin{cases}
  0,&k\leq N,\\
  \alpha_k\varphi(t\mu_k)I,&k>N,
 \end{cases}
 \qquad
 \alpha_k=\prod_{\ell=0}^N\left(1-\frac{\mu_\ell^2}{\mu_k^2}\right)
 \quad(k>N).
\]
Thus, $Q_tY=0$ for every $Y\in\mathscr{P}_N$. Finite propagation for $\psi(tA)$,
as in \eqref{eq:kernel}, and the locality of $\mathcal D_N(L)$ give
\[
 \supp K_{Q_t}\subset\{(x,y)\in X\times X:\dist(x,y)\leq c_Qt\}.
\]
As $0<\alpha_{N+1}\leq\alpha_k\leq1$ for $k>N$, the spectral
theorem gives, for $h\in L^2(X)$ and $T>0$,
\begin{equation}\label{eq:qsquare}
 \int_0^T\nm{Q_t h}2X^2\dt
 \leq\left(\int_0^\infty|\varphi(u)|^2\frac{\dd u}{u}\right)
 \nm h2X^2\lesssim\nm h2X^2.
\end{equation}

The next two lemmas control the projections and the multipliers
needed to invert the reproducing formula on the range of $H_N$.

\begin{lem}\label{lem:high}
 Let $0<\beta<\pi/2$ be fixed and let $\mathscr{K}$ be a
 Hilbert space. Then, for every $g\in C^\infty(X;\mathscr{K})$
 and $x\in X$, we have
 \[
 \mathcal{N}_\beta(\Pi g)(x)
 +\mathcal{N}_\beta(H_Ng)(x)
 \lesssim_N \mathcal{N}_\beta g(x).
 \]
 Moreover, for every $s\geq0$,
 \begin{equation}\label{eq:high}
  \mathcal{N}_\beta(C_sH_Ng)(x)
  \lesssim_N e^{-(N+1)s}\mathcal{N}_\beta g(x).
 \end{equation}
 The implied constants are independent of $\mathscr{K}$.
\end{lem}
\begin{proof}
Fix $0<r_*<\sin\beta$ and write $g_{r_*}(\omega)=\mathcal P_{r_*\omega}g$.
For the degree-$k$ projection $\Pi_k$ we have
$\Pi_k g_{r_*}=r_*^k\Pi_k g$. By the addition formula, the kernel
of $\Pi_k$ satisfies
$\int_X|K_k(\xi,\omega)|^2\dd\sigma(\omega)=\dim\HH_k$.
Since $\overline{B(0,r_*)}\subset\Gamma_{\beta}(x)$, Cauchy--Schwarz gives
\begin{equation}\label{eq:proj}
 \nm{\Pi_k g}\infty{X;\mathscr K}
 \leq r_*^{-k}(\dim\HH_k)^{1/2}\sup_{|z|\leq r_*}|\mathcal P_zg|
 \lesssim (1+k)^{(d-1)/2}r_*^{-k}\inf_X\mathcal N_\beta g .
\end{equation}
The Poisson kernel is positive and has integral 1. Summing
\eqref{eq:proj} over $k\leq N$ therefore proves the estimate for
$\Pi g$, and the corresponding estimate for $H_Ng$ follows immediately
from $H_N=I-\Pi$ and the sublinearity of $\mathcal{N}_\beta$.

Each cone $\Gamma_{\beta}(x)$ is convex and contains the origin. Hence
$\mathcal P_z(C_sh)=\mathcal P_{e^{-s}z}h$ implies
$\mathcal N_\beta(C_sh)\leq\mathcal N_\beta h$.
This proves \eqref{eq:high} for $0\leq s\leq 1+|\log r_*|$,
with a constant depending on $N$ and $\beta$.
For larger $s$, we have $e^{-s}/r_*\leq e^{-1}$, so \eqref{eq:proj} gives
\[
 \mathcal N_\beta(C_sH_Ng)(x)
 \leq\sum_{k>N}e^{-sk}\nm{\Pi_k g}\infty{X;\mathscr K}
 \lesssim_N e^{-(N+1)s}\inf_X\mathcal N_\beta g .
\]
All estimates are independent of $\mathscr K$.
\end{proof}

For $T,\lambda>0$, set
\[
 c_T(\lambda)=\int_0^{T\lambda}\varphi(u)e^{-u}\dd u,\qquad
 c_\infty=\int_0^\infty\varphi(u)e^{-u}\dd u>0.
\]
Define $\mathcal B_N$ and $\mathcal T_N$ to vanish on $\mathscr{P}_N$ and set
\[
 \mathcal B_N|_{\HH_k}=\frac{I}{\alpha_k c_T(\mu_k)}\quad(k>N),
 \qquad \mathcal T_N=AD^{-1}\mathcal B_N,
\]
where $D=A-\gamma I$ is inverted on the range of $H_N$.

\begin{lem}\label{lem:correct}
 Fix $0<\beta<\pi/2$ and let $\mathscr{K}$ be a Hilbert space.
 For $T$ sufficiently large and every
 $g\in C^\infty(X;\mathscr{K})$, we have
 \[
 \mathcal{N}_\beta(\mathcal{B}_Ng)(x)
 +\mathcal{N}_\beta(\mathcal{T}_Ng)(x)
 \lesssim_N\mathcal{N}_\beta g(x),
 \qquad x\in X.
 \]
 The implied constant is independent of $T$ and $\mathscr{K}$.
 The corresponding estimates also hold for the product
 non-tangential maximal function when either operator acts
 in one of the two variables.
\end{lem}
\begin{proof}
We treat the two factors of the multiplier of $\mathcal B_N$ separately.
For $0\leq\ell\leq N$ with $\mu_\ell>0$, the Laplace transform gives
\[
 R_\ell=(A^2-\mu_\ell^2I)^{-1}H_N
 =\int_0^\infty\frac{\sinh(\mu_\ell s)}{\mu_\ell}e^{-sA}H_N\dd s,
\]
where the inverse is taken on the range of $H_N$. Indeed, the integral
has multiplier $(\mu_k^2-\mu_\ell^2)^{-1}$ for $k>N$ and vanishes
on $\mathscr{P}_N$. By $e^{-sA}=e^{-\gamma s}C_s$ and \eqref{eq:high},
\[
 \mathcal N_\beta(R_\ell g)(x)
 \lesssim_N\mathcal N_\beta g(x)
 \int_0^\infty\frac{\sinh(\mu_\ell s)}{\mu_\ell}e^{-\mu_{N+1}s}\dd s
 =\frac{\mathcal N_\beta g(x)}{\mu_{N+1}^2-\mu_\ell^2}.
\]
Since $1+\mu_\ell^2/(\mu_k^2-\mu_\ell^2)=(1-\mu_\ell^2/\mu_k^2)^{-1}$,
we obtain
\[
 \sum_{k>N}\alpha_k^{-1}\Pi_k
 =\prod_{\substack{0\leq\ell\leq N\\ \mu_\ell>0}}
 (I+\mu_\ell^2R_\ell)\,H_N .
\]
Each factor satisfies the required pointwise estimate, as does $H_N$
by Lemma~\ref{lem:high}.
Next choose $T$ so large that $c_T(\mu_{N+1})\geq c_\infty/2$ and
$T/2\geq1+|\log r_*|$, with $r_*$ as in \eqref{eq:proj}.
Since $\varphi\geq0$, we have $c_T(\mu_k)\geq c_T(\mu_{N+1})$
for $k>N$. Hence
\[
 0\leq d_k(T):=\frac1{c_T(\mu_k)}-\frac1{c_\infty}
 =\frac{\int_{T\mu_k}^\infty\varphi(u)e^{-u}\dd u}
 {c_\infty c_T(\mu_k)}
 \lesssim e^{-T\mu_k/2}.
\]
The operator with multiplier $c_T(\mu_k)^{-1}$ on the high modes
and zero on $\mathscr{P}_N$ is $c_\infty^{-1}H_N+\sum_{k>N}d_k(T)\Pi_k$.
By \eqref{eq:proj},
\[
 \sum_{k>N}d_k(T)\nm{\Pi_k g}\infty{X;\mathscr K}
 \lesssim\inf_X\mathcal N_\beta g
 \sum_{k>N}(1+k)^{(d-1)/2}e^{-k}.
\]
This proves the bound uniformly in $T$. Composing the two operators
gives the assertion for $\mathcal B_N$.
Finally, $D$ has eigenvalue $k$ on $\HH_k$, so
\[
 AD^{-1}H_N=H_N+\gamma\int_0^\infty C_sH_N\dd s.
\]
The integral converges in operator norm on $L^2(X)$ since
$\|C_sH_N\|_{2\to2}=e^{-(N+1)s}$. Applying \eqref{eq:high} to
$\mathcal B_Ng=H_N\mathcal B_Ng$ proves the bound for $\mathcal T_N$.
For the product estimates, fix the Poisson variable in the other ball,
apply the one-parameter estimate, and take the supremum over the
remaining cone.
\end{proof}

Fix $T$ large enough for Lemma~\ref{lem:correct} on both factors.
Let $\mathscr H_X=L^2(X\times(0,T),\dd\sigma\,dt/t)$ and define
\[
 \mathfrak A_bF(x)^2=\int_0^T\int_X |F(y,t)|^2
 \frac{\one_{B(y,bt)}(x)}{V(bt)}\dd\sigma(y)\dt,\qquad
 \|F\|_{T_2^p}=\nm{\mathfrak A_bF}pX .
\]
Here $V(bt)=\sigma(B(y,bt))$, and a ball of radius greater than
$\diam(X)$ is all of $X$. We write $T_2^p$ for the space of
measurable functions with finite quasi-norm. Define
\[
 Gg(\cdot,t)=tAe^{-tA}\mathcal B_Ng,\qquad
 \Q F=\int_0^TQ_tF(\cdot,t)\dt .
\]
The synthesis integral is understood by duality. By self-adjointness
and \eqref{eq:qsquare}, $\nm{\Q F}2X\lesssim\|F\|_{\mathscr H_X}$.
The lower bounds for $\alpha_k$ and $c_T(\mu_k)$ give $L^2(X)$
boundedness of $\mathcal B_N$. Thus the spectral theorem yields
\[
 \|Gg\|_{\mathscr H_X}^2\leq\tfrac14\nm{\mathcal B_Ng}2X^2
 \lesssim\nm g2X^2,
\]
since $\int_0^\infty u e^{-2u}\dd u=1/4$. For smooth $g$, let $u$ be the Poisson integral of $h=\mathcal T_Ng$.
Since $Dh=A\mathcal B_Ng$, setting $r=e^{-t}$ gives
\[
 Gg(y,t)=-te^{-\gamma t}\partial_t(C_th)(y)
 =tr^{\gamma+1}\partial_ru(ry).
\]
As $2\gamma+1=d-1$, the change of variables $t=-\log r$ gives
\[
 \mathfrak A_b(Gg)(x)^2
 =\int_{e^{-T}}^1\int_{\dist(x,y)<bt}
 |\partial_ru(ry)|^2\frac{t}{V(bt)}r^{d-1}\dd\sigma(y)\dd r .
\]
On this region, $|ry-rx|<brt\leq b(1-r)$, so $ry\in\Gamma_\alpha(x)$.
Also $t/V(bt)\asymp_{b,T}(1-r)^{2-d}$ for $0<t<T$.
Thus $\mathfrak A_b(Gg)\lesssim\mathcal A_\alpha h$.
Theorem~\ref{prop:forward} and Lemmas~\ref{lem:correct}
and~\ref{lem:radial} now give
\[
 \|Gg\|_{T_2^p}\lesssim\nm{\mathcal N_\beta h}pX
 \lesssim\nm{\mathcal N_\beta g}pX\lesssim\hn gX .
\]

On $Z$, let $\mathscr H_Z=L^2(Z\times(0,T)^2,\dd\mu\,dt/t\,ds/s)$.
We use the product versions of these operators,
\begin{align*}
 \mathfrak A_bF(x)^2
 &=\int_0^T\int_0^T\int_Z |F(y,t,s)|^2
 \frac{\one_{B(y_1,bt)}(x_1)}{V_1(bt)}
 \frac{\one_{B(y_2,bs)}(x_2)}{V_2(bs)}\dd\mu(y)\dt\ds,\\
 Gf(\cdot,t,s)&=(tA_1e^{-tA_1}\mathcal B_{N_1})
 (sA_2e^{-sA_2}\mathcal B_{N_2})f,\\
 \Q_1\Q_2F&=\int_0^T\int_0^T Q_t^{(1)}Q_s^{(2)}
 F(\cdot,t,s)\dt\ds ,
\end{align*}
where $V_i(r)=\sigma_i(B(y_i,r))$. Now we turn to establish  the truncated Calder\'on reproducing formula. 
\begin{prop}\label{prop:repr}
 For every $g\in C^\infty(X)$, we have
 \[
 g=\Pi g+\Q Gg
 \qquad\text{in }L^2(X).
 \]
 Moreover, for every $f\in C^\infty(Z)$, setting
 $f^{hh}=(I-\Pi_1)(I-\Pi_2)f$, we have
 \begin{equation}\label{eq:prepr}
  f^{hh}=\Q_1\Q_2Gf
  \quad\text{in }L^2(Z),
  \qquad
  \nm{\mathfrak{A}_b(Gf)}pZ\lesssim\hn fZ.
 \end{equation}
 In addition, the product operator $\Q_1\Q_2$
 is bounded from $\mathscr{H}_Z$ to $L^2(Z)$.
\end{prop}
\begin{proof}
The one-parameter $L^2$ bounds in each variable give
\[
 \|Gf\|_{\mathscr H_Z}\lesssim\nm f2Z,\qquad
 \nm{\Q_1\Q_2F}2Z\lesssim\|F\|_{\mathscr H_Z}.
\]
On $\HH_k$ with $k>N$, the multiplier of $\Q G$ is
\[
 \frac1{c_T(\mu_k)}\int_0^T\varphi(t\mu_k)\mu_ke^{-t\mu_k}\dd t
 =\frac1{c_T(\mu_k)}\int_0^{T\mu_k}\varphi(u)e^{-u}\dd u=1.
\]
It vanishes for $k\leq N$. Thus $\Q G=I-\Pi$ on $L^2(X)$.
Applying this identity in both variables gives the first part
of \eqref{eq:prepr}.
For $h=\mathcal T_{N_1}\mathcal T_{N_2}f$ we have
\[
 Gf(\cdot,t,s)=ts e^{-\gamma_1t-\gamma_2s}
 \partial_t\partial_s(C_t^{(1)}C_s^{(2)}h).
\]
The cone inclusion and weight comparison above apply in each variable,
so $\mathfrak A_b(Gf)\lesssim\mathcal A_\alpha h$.
The product estimates in Theorem~\ref{prop:forward} and
Lemmas~\ref{lem:correct} and~\ref{lem:radial} give
\[
 \nm{\mathfrak A_b(Gf)}pZ\lesssim\nm{\mathcal N_\beta h}pZ
 \lesssim\nm{\mathcal N_\beta f}pZ\lesssim\hn fZ .
\]
\end{proof}

For $z\in\Gamma_\beta(x)$ and $y\in X$, \eqref{eq.13} gives
$|z-y|\asymp_\beta\delta(z)+\dist(x,y)$. Differentiating the Poisson
kernel in the source variable therefore gives, for every integer $j\geq0$,
\begin{equation}\label{eq:poissker}
 |\nabla_y^jP_z(y)|\lesssim_{\beta,j}
 \frac{\delta(z)}{(\delta(z)+\dist(x,y))^{d+j}}.
\end{equation}

\begin{lem}\label{lem:onebound}
For each fixed $0<\beta<\pi/2$, every local or global atom $a$
in Definition~\ref{def:oneatom} satisfies $\nm{\mathcal N_\beta a}pX\lesssim1$.
\end{lem}
\begin{proof}
For a global atom the result follows from the $L^2$ maximal estimate
and $\sigma(X)=1$. Let $a$ be a local atom supported in $B=B(x_B,r)$,
and set $B^*=B(x_B,4r)$. By H\"older's inequality and the size condition,
$\nm a1X\leq\sigma(B)^{1/2}\nm a2X\lesssim r^{-b_p}$ and
\[
 \int_{B^*}(\mathcal N_\beta a)^p\dd\sigma
 \leq\sigma(B^*)^{1-p/2}\nm{\mathcal N_\beta a}2X^p
 \lesssim\sigma(B)^{1-p/2}\nm a2X^p\leq1.
\]

For $x\notin B^*$, put $\rho=\dist(x,x_B)$ and fix $z\in\Gamma_\beta(x)$.
Rotate $x_B$ to the north pole and write
$y=\Psi(v)=(v,\sqrt{1-|v|^2})$ near $x_B$.
Let $P_{z,N}$ be the Taylor polynomial of $P_z\circ\Psi$ at $0$
of degree $N$. Since $v$ consists of the first $d-1$ coordinates
of $y$, this polynomial restricts to an element of $\mathscr{P}_N$ on $X$.
For $y\in B$ we have $\dist(x,y)\asymp\rho$, so \eqref{eq:poissker}
and Taylor's theorem give
\[
 |P_z(\Psi(v))-P_{z,N}(v)|
 \lesssim r^{N+1}\frac{\delta(z)}{(\delta(z)+\rho)^{d+N+1}}
 \lesssim r^{N+1}\rho^{-d-N}.
\]
Subtracting this polynomial in the Poisson integral and using the
moments of $a$ yields
$\mathcal N_\beta a(x)\lesssim r^{N+1-b_p}\rho^{-d-N}$.
Since $\eps=p(N+1-b_p)>0$, geodesic polar coordinates give
\[
 \int_{X\setminus B^*}(\mathcal N_\beta a)^p\dd\sigma
 \lesssim r^\eps\int_{4r}^\pi\rho^{-1-\eps}\dd\rho\lesssim1.
 \qedhere
\]
\end{proof}

\begin{proof}[Proof of Theorem~\ref{thm:oneatom}]
For $g\in C^\infty(X)$, Proposition~\ref{prop:repr} gives
$g=\Pi g+\Q F$ in $L^2(X)$, where $F=Gg\in T_2^p\cap\mathscr H_X$.
By \eqref{eq:proj} and Lemma~\ref{lem:radial},
\[
 \nm{\Pi g}2X\lesssim_N\inf_X\mathcal N_\beta g
 \leq\nm{\mathcal N_\beta g}pX\lesssim\hn gX .
\]
Thus $\Pi g$, if nonzero, is a global atom multiplied by
$\nm{\Pi g}2X$.
Set $\widetilde F(y,s)=F(y,s/b)$ for $0<s<bT$ and zero otherwise.
The substitution $s=bt$ gives
$\|\widetilde F\|_{T^{p,2}(X)}=\|F\|_{T_2^p}$ for the standard tent space on $X$.
Since $X$ is doubling, we may apply Amenta's atomic decomposition
\cite[Theorem~1.6]{r19} with $q=2$. Writing
$A_j(y,t)=\widetilde A_j(y,bt)$ for the resulting atoms
$\widetilde A_j$ and $0<t<T$, we obtain
\[
 F=\sum_{j\geq1}\lambda_j A_j\quad\text{in }T_2^p,\qquad
 \sum_{j\geq1}|\lambda_j|^p\lesssim\|F\|_{T_2^p}^p\lesssim\hn gX^p .
\]
Each $A_j$ is supported where $B(y,bt)\subset B_j$ for some geodesic
ball $B_j$, and $\|A_j\|_{\mathscr H_X}\leq\sigma(B_j)^{1/2-1/p}$.
To apply $\Q$, we arrange convergence in $\mathscr H_X$ as well.
Omit zero coefficients and put
\[
 S_n=\sum_{j=1}^n\lambda_jA_j,\qquad
 W_n=\sum_{j=1}^n|\lambda_j A_j|,\qquad
 F_n=\frac{F}{|F|}\min\{|F|,W_n\},
\]
with $F_n=0$ where $F=0$ and $F_0=0$.
The errors $|F-F_n|=(|F|-W_n)_+$ decrease and are bounded by
$|F-S_n|$. Their limit has zero tent quasi-norm by Fatou's lemma
and hence vanishes almost everywhere by Tonelli's theorem.
Since the $F_n$ have the same phase as $F$ wherever they are nonzero,
\[
 |F_j-F_{j-1}|\leq|\lambda_j A_j|,\qquad
 \sum_{j\geq1}|F_j-F_{j-1}|=|F|\quad\text{a.e.}
\]
Replacing $A_j$ by $(F_j-F_{j-1})/\lambda_j$ preserves both the support
and size bounds. The new series converges in
$\mathscr H_X$ by dominated convergence.
Keeping the same notation for the new atoms, we have
\[
 H_Ng=\sum_{j\geq1}\lambda_j\Q A_j\quad\text{in }L^2(X),\qquad
 \nm{\Q A_j}2X\lesssim\|A_j\|_{\mathscr H_X}
 \leq\sigma(B_j)^{1/2-1/p}.
\]
Finite propagation and $c_Q<b$ imply that $\Q A_j$ vanishes almost
everywhere outside $B_j$. For $Y\in\mathscr{P}_N$, self-adjointness gives
\[
 \inner{\Q A_j}{Y}=\int_0^T\inner{A_j(\cdot,t)}{Q_tY}\dt=0.
\]
If $r_{B_j}<r_0$, a fixed rescaling makes $\Q A_j$ a local atom.
Otherwise $\sigma(B_j)$ is bounded below, so a fixed rescaling gives
a global atom. Absorbing these constants into the coefficients and combining
the two frequency components, we obtain an atomic expansion
\[
g=\sum_{j\geq0}\lambda_ja_j
\qquad\text{in }L^2(X),
\qquad
\sum_{j\geq0}|\lambda_j|^p\lesssim\hn gX^p,
\]
where the term corresponding to $j=0$ is omitted if
$\Pi g=0$.

By the $L^2$ maximal estimate and smooth approximation,
$L^2(X)$ embeds continuously into $H^p(X)$.
Thus the preceding expansion also converges in $H^p(X)$. For any finite family of atoms,
Lemma~\ref{lem:onebound} and $p$-subadditivity give
\[
 \hn{\sum_j\lambda_ja_j}X^p
 \leq\sum_j|\lambda_j|^p\hn{a_j}X^p\lesssim\sum_j|\lambda_j|^p .
\]
This proves the converse and allows arbitrary regrouping of series
with $\ell^p$ coefficients. Convergence in distributions follows
from Remark~\ref{re1}.

For general $g\in H^p(X)$ choose smooth $g_k$ with
$\hn{g-g_k}X^p\leq2^{-k}\hn gX^p$ for $k\geq1$ and put $g_0=0$.
Then $g=\sum_{k\geq1}(g_k-g_{k-1})$ in $H^p(X)$ and
$\sum_{k\geq1}\hn{g_k-g_{k-1}}X^p\lesssim\hn gX^p$.
Combining the expansions of these differences proves the required
coefficient bound. Taking the infimum gives the equivalence.
\end{proof}

We next prove a one-parameter estimate that can be applied in either
variable while the other is treated as a Hilbert space parameter.
For $i=1,2$, set
\[
 \mathscr K_i=L^2(B^{d_i},\delta_i(z)^{2-d_i}\dd z;\mathbb C^{d_i}),
 \qquad [T_i g(x)](z)=\one_{\Gamma_{\alpha_i}(x)}(z)\nabla_z\mathcal P_zg .
\]
Then $\mathcal A_i g(x)=\|T_i g(x)\|_{\mathscr K_i}$ and
$\mathcal A_\alpha f(x)=\|(T_1\otimes T_2)f(x)\|_{\mathscr K_1\otimes\mathscr K_2}$.
The kernel $[K_i(x,y)](z)=\one_{\Gamma_{\alpha_i}(x)}(z)\nabla_zP_z(y)$
satisfies, for every integer $j\geq0$,
\begin{equation}\label{eq:areakernel}
 \|\nabla_y^jK_i(x,y)\|_{\mathscr K_i}
 \lesssim_j\dist(x,y)^{1-d_i-j},\qquad x\ne y.
\end{equation}
Indeed, for $\rho=\dist(x,y)$ and $z=(1-\delta)\omega\in\Gamma_{\alpha_i}(x)$,
we have $|z-y|\asymp\delta+\rho$ and $|\omega-x|\lesssim\delta$.
Differentiation gives $|\nabla_y^j\nabla_zP_z(y)|\lesssim_j|z-y|^{-d_i-j}$.
Consequently,
\[
\sigma_i\big(\{\omega\in X_i:
(1-\delta)\omega\in\Gamma_{\alpha_i}(x)\}\big)
\lesssim\delta^{d_i-1}. 
\]
Using polar coordinates, we therefore obtain
\[
 \|\nabla_y^jK_i(x,y)\|_{\mathscr K_i}^2
 \lesssim_j\int_0^1\frac{\delta}{(\delta+\rho)^{2(d_i+j)}}\dd\delta
 \lesssim_j\rho^{2(1-d_i-j)}.
\]

Let $b\in L^2(X_i;\mathscr K)$ be supported in a dyadic cube $J$
and satisfy $\int_J b\overline Y\dd\sigma_i=0$ for all $Y\in\mathscr{P}_{i,N_i}$.
Uniformly in the Hilbert space $\mathscr K$, we have
\begin{equation}\label{eq:hilbertatom}
 \int_{X_i}\|T_i b(x)\|_{\mathscr K_i\otimes\mathscr K}^p\dd\sigma_i(x)
 \lesssim |J|^{1-p/2}\nm b2{X_i;\mathscr K}^p .
\end{equation}
More precisely, for any dyadic ancestor $\widehat J$ of $J$,
including $J$ itself, we have
\begin{equation}\label{eq:hilberttail}
 \int_{(C_*\widehat J)^c}\|T_i b(x)\|_{\mathscr K_i\otimes\mathscr K}^p
 \dd\sigma_i(x)
 \lesssim |J|^{1-p/2}\nm b2{X_i;\mathscr K}^p
 \left(\frac{\ell(J)}{\ell(\widehat J)}\right)^{\eps_i}.
\end{equation}

To prove \eqref{eq:hilberttail}, set $r=\ell(J)$ and $s=\ell(\widehat J)$.
For $C_*$ sufficiently large, the region of integration is empty
unless $J$ lies in a coordinate chart. On this region,
$\rho=\dist(x,c_J)\gtrsim s$ and $\dist(x,y)\asymp\rho$ for $y\in J$.
As in Lemma~\ref{lem:onebound}, expand $K_i(x,\cdot)$ at $c_J$
in graph coordinates through degree $N_i$. The polynomial has
coefficients in $\mathscr K_i$, and its scalar monomials belong
to $\mathscr{P}_{i,N_i}$. The moments remove this polynomial, so
\eqref{eq:areakernel} and Cauchy--Schwarz give
\[
 \|T_i b(x)\|_{\mathscr K_i\otimes\mathscr K}
 \lesssim r^{N_i+1}\rho^{-d_i-N_i}|J|^{1/2}\nm b2{X_i;\mathscr K}.
\]
In geodesic polar coordinates, \eqref{eq:exponents} gives
\[
 \int_{cs}^{\pi}\rho^{d_i-2-p(d_i+N_i)}\dd\rho
 =\int_{cs}^{\pi}\rho^{-1-\eps_i}\dd\rho\lesssim s^{-\eps_i}.
\]
Using $|J|\asymp r^{d_i-1}$, we obtain \eqref{eq:hilberttail} from
\[
 |J|^{p/2}r^{p(N_i+1)}s^{-\eps_i}
 =|J|^{p/2}r^{(d_i-1)(1-p)}(r/s)^{\eps_i}
 \asymp |J|^{1-p/2}(r/s)^{\eps_i}.
\]
Taking $\widehat J=J$ leaves only $C_*J$ in \eqref{eq:hilbertatom}.
There H\"older's inequality and the $L^2$ estimate for $T_i$ give the
claim because $|C_*J|\lesssim |J|$. The $L^2$ estimate is uniform
in $\mathscr K$ by summing the scalar estimates over orthonormal
coordinates.

\begin{lem}\label{lem:tails}
 Let $b\in L^2(Z)$ be supported in a dyadic rectangle
 $R=I\times J$ and satisfy the cancellation conditions in
 both variables in Definition~\ref{def:strong}.
 Let $\widehat I$ and $\widehat J$ be dyadic ancestors of
 $I$ and $J$, respectively. Then, for a sufficiently large
 fixed constant $C_*>0$, we have
 \begin{align*}
  \int_{(C_*\widehat I)^c\times X_2}
  (\mathcal{A}_\alpha b)^p\dd\mu
  &\lesssim |R|^{1-p/2}\nm b2Z^p
  \left(\frac{\ell(I)}{\ell(\widehat I)}\right)^{\eps_1},\\
  \int_{X_1\times(C_*\widehat J)^c}
  (\mathcal{A}_\alpha b)^p\dd\mu
  &\lesssim |R|^{1-p/2}\nm b2Z^p
  \left(\frac{\ell(J)}{\ell(\widehat J)}\right)^{\eps_2},
 \end{align*}
 where $\eps_1$ and $\eps_2$ are given by
 \eqref{eq:exponents}.
\end{lem}
\begin{proof}
For almost every $x_1$, the function $T_1b(x_1,\cdot)$ takes values
in $\mathscr K_1$, is supported in $J$, and has the required moments
in the second variable. Indeed, $T_1$ commutes with multiplication
by $\one_J$ and with $\Pi_2$. Applying \eqref{eq:hilbertatom}
in the second variable gives
\[
 \int_{X_2}(\mathcal A_\alpha b(x_1,x_2))^p\dd\sigma_2(x_2)
 \lesssim |J|^{1-p/2}\nm{T_1b(x_1,\cdot)}2{X_2;\mathscr K_1}^p .
\]
Now view $b$ as an $L^2(X_2)$-valued function supported in $I$.
Its first-variable moments vanish in $L^2(X_2)$ by Fubini's theorem.
Integrating the last inequality over $(C_*\widehat I)^c$ and applying
\eqref{eq:hilberttail} with $\mathscr K=L^2(X_2)$ gives the first
estimate, since $\mathscr K_1\otimes L^2(X_2)=L^2(X_2;\mathscr K_1)$.
Interchanging the variables gives the second.
\end{proof}

To sum the estimates of Lemma~\ref{lem:tails} over maximal rectangles,
we use the following weighted form of Journ\'e's covering lemma.

\begin{lem}\label{lem:cover}
 Let $U\subset Z$ be an open set and fix a sufficiently
 small constant $\kappa\in(0,1)$. Set
 \[
 U_0=U,\qquad U_j=U_{j-1}^{(\kappa)},
 \qquad j=1,2.
 \]
 For each $R=I\times J\in\mathscr{M}_{\mathscr{D}}(U)$,
 let $\widehat I_R$ be the largest dyadic ancestor of $I$
 such that $\widehat I_R\times J\subset U_1$,
 and let $\widehat J_R$ be the largest dyadic ancestor of
 $J$ such that $\widehat I_R\times\widehat J_R\subset U_2$.
 Write
 \[
 \alpha_R=\frac{\ell(I)}{\ell(\widehat I_R)},
 \qquad
 \beta_R=\frac{\ell(J)}{\ell(\widehat J_R)}.
 \]
 Then, for every $\eta>0$, we have
 \[
 \sum_{R\in\mathscr{M}_{\mathscr{D}}(U)}
 |R|(\alpha_R^\eta+\beta_R^\eta)
 \lesssim_\eta |U|.
 \]
 Moreover, for the fixed constant $C_*$ in
 Lemma~\ref{lem:tails}, the set
 \[
 W=\bigcup_{R\in\mathscr{M}_{\mathscr{D}}(U)}
 (C_*\widehat I_R)\times(C_*\widehat J_R)
 \]
 satisfies $|W|\lesssim |U|$.
\end{lem}
\begin{proof}
We adapt the proof of \cite[Lemma~5.1]{r21} to our rooted grids.
Let $\mathscr M_i(O)$ consist of the dyadic rectangles in an open set
$O$ that are maximal in the $i$th coordinate.
For $P=I\times J\in\mathscr M_2(O)$, let $I^d$ be the largest ancestor
of $I$ such that $|(I^d\times J)\cap O|>|I^d\times J|/2$.
We first prove that
\begin{equation}\label{eq:journe}
 \sum_{P=I\times J\in\mathscr M_2(O)}
 |P|\left(\frac{\ell(I)}{\ell(I^d)}\right)^\eta
 \lesssim_\eta |O|.
\end{equation}
For each such $P$, set
\[
 E_P=P\setminus
 \bigcup_{\substack{P'=I'\times J'\in\mathscr M_2(O)\\I'\supsetneq I^d}}P'.
\]
We have $|E_P|\geq |P|/2$. Indeed, if $I^d=X_1$, nothing is removed.
Otherwise, let $I^+$ be the parent of $I^d$ and let $D$ be the union
of $J\cap J'$ over the rectangles in the displayed union.
Every such $I'$ contains $I^+$, so
\[
 I^+\times D\subset (I^+\times J)\cap O,\qquad
 |I^+|\,|D|\leq\tfrac12|I^+|\,|J|
\]
by maximality of $I^d$. Thus $|P\setminus E_P|=|I|\,|D|\leq|P|/2$.
For $x$ in the union of the $E_P$, let $I_x$ be the largest first
cube among the rectangles of $\mathscr M_2(O)$ containing $x$.
It exists because these cubes form a chain in a rooted grid.
If $x\in E_P$, then $I\subseteq I_x\subseteq I^d$.
For each $I$ there is at most one such $J$ by maximality in the
second coordinate. Summing over generations gives
\[
 \sum_{P:\,x\in E_P}\left(\frac{\ell(I)}{\ell(I^d)}\right)^\eta
 \leq\sum_{\substack{x_1\in I\\I\subseteq I_x}}
 \left(\frac{\ell(I)}{\ell(I_x)}\right)^\eta\lesssim_\eta1.
\]
Integration over $O$ proves \eqref{eq:journe}. The same estimate
holds with the coordinates interchanged.

Each dyadic rectangle lies in a product of geodesic balls of comparable
measure. Hence, for a fixed sufficiently small $\kappa$,
$|P\cap O|>|P|/2$ implies $P\subset O^{(\kappa)}$.
Taking $O=U$ gives $I^d\subseteq\widehat I_R$ for every
$R\in\mathscr M_{\mathscr D}(U)$. Since this family is contained in
$\mathscr M_2(U)$, \eqref{eq:journe} bounds $\sum_R|R|\alpha_R^\eta$
by $C_\eta|U|$.

For the other sum, group the rectangles by
$P_R=\widehat I_R\times J\in\mathscr M_1(U_1)$.
For fixed $P_R=P=K\times J$, the original cubes $I$ are disjoint
by maximality of $R$ in $U$, so $\sum_{R:\,P_R=P}|R|\leq|P|$.
Let $J^d(P)$ be the largest ancestor of $J$ for which
$|(K\times J^d(P))\cap U_1|>|K\times J^d(P)|/2$.
Then $K\times J^d(P)\subset U_2$, so $J^d(P)\subseteq\widehat J_R$
whenever $P_R=P$. The other version of \eqref{eq:journe} now gives
\[
 \sum_R|R|\beta_R^\eta
 \leq\sum_{P=K\times J\in\mathscr M_1(U_1)}
 |P|\left(\frac{\ell(J)}{\ell(J^d(P))}\right)^\eta
 \lesssim_\eta |U_1|\lesssim |U|.
\]

Finally, $\widehat I_R\times\widehat J_R\subset U_2$ occupies a fixed
positive proportion of $(C_*\widehat I_R)\times(C_*\widehat J_R)$.
Thus $W\subset U_2^{(\theta')}$ for some fixed $\theta'>0$.
Applying \eqref{eq:halo} successively gives $|W|\lesssim|U|$.
\end{proof}

The next estimate uses the $L^2$ norm of the full sum on $W$ and the
individual cancellation conditions on $W^c$.

\begin{prop}\label{prop:whole}
 Let $U\subset Z$ be an open set and suppose that
 \[
 g=\sum_{R\in\mathscr{M}_{\mathscr{D}}(U)}b_R
 \]
 converges in $L^2(Z)$, where each $b_R$
 is supported in $R$ and satisfies the cancellation conditions
 in both variables in Definition~\ref{def:strong}.
 If
 \[
 \sum_{R\in\mathscr{M}_{\mathscr{D}}(U)}
 \nm{b_R}2Z^2<\infty,
 \]
 then
 \[
 \nm{\mathcal{A}_\alpha g}pZ^p
 \lesssim |U|^{1-p/2}
 \left[
 \nm g2Z^p+
 \left(\sum_{R\in\mathscr{M}_{\mathscr{D}}(U)}
 \nm{b_R}2Z^2\right)^{p/2}
 \right].
 \]
\end{prop}
\begin{proof}
Let $W$, $\alpha_R$ and $\beta_R$ be as in Lemma~\ref{lem:cover}.
By H\"older's inequality and \eqref{eq:l2},
\[
 \int_W(\mathcal A_\alpha g)^p\dd\mu
 \leq |W|^{1-p/2}\nm{\mathcal A_\alpha g}2Z^p
 \lesssim |U|^{1-p/2}\nm g2Z^p .
\]
For a finite partial sum $g_{\mathscr F}=\sum_{R\in\mathscr F}b_R$,
write $w_R=\alpha_R^{\eps_1}+\beta_R^{\eps_2}$ and $q=2/(2-p)$.
For each $R$, we have
\[
 W^c\subset \big((C_*\widehat I_R)^c\times X_2\big)
 \cup\big(X_1\times(C_*\widehat J_R)^c\big).
\]
By $p$-subadditivity, Lemma~\ref{lem:tails} and H\"older's inequality,
\begin{align*}
 \int_{W^c}(\mathcal A_\alpha g_{\mathscr F})^p\dd\mu
 &\lesssim\sum_{R\in\mathscr F}|R|^{1-p/2}\nm{b_R}2Z^p w_R\\
 &\leq\left(\sum_{R\in\mathscr F}\nm{b_R}2Z^2\right)^{p/2}
 \left(\sum_{R\in\mathscr F}|R|w_R^q\right)^{1-p/2}.
\end{align*}
Since $w_R^q\lesssim\alpha_R^{q\eps_1}+\beta_R^{q\eps_2}$ and both
exponents are positive, Lemma~\ref{lem:cover} gives
$\sum_R|R|w_R^q\lesssim |U|$. Along the given sequence of partial sums,
\[
 \nm{\mathcal A_\alpha g_{\mathscr F}-\mathcal A_\alpha g}pZ
 \leq\nm{\mathcal A_\alpha(g_{\mathscr F}-g)}2Z
 \lesssim\nm{g_{\mathscr F}-g}2Z\longrightarrow0
\]
by \eqref{eq:l2} and $\mu(Z)=1$. Passing to the limit and adding the
estimate on $W$ proves the proposition.
\end{proof}

\begin{cor}\label{cor:atoms}
 Every atom $a$ in Definition~\ref{def:all} satisfies $\hn aZ\lesssim1$,
 where the implied constant is independent of $a$.
\end{cor}
\begin{proof}
By \eqref{eq:l2} and smooth approximation, $L^2(Z)$ embeds continuously
into $H^p(Z)$. For a strong product atom, Proposition~\ref{prop:whole}
and Definition~\ref{def:strong} give
\[
 \nm{\mathcal A_\alpha a}pZ^p
 \lesssim |U|^{1-p/2}|V|^{p/2-1}
 =(|U|/|V|)^{1-p/2}\leq1.
\]
The separate mean-zero conditions pass from $a_R$ to $a$ in $L^2(Z)$.
Hence Theorem~\ref{thm:ball} gives $\hn aZ\lesssim1$, by approximation
with finite harmonic sums preserving both cancellations.

For type \textup{(ii)}, the radial maximal function factors, so
\[
 \hn{a_1\otimes e_{2,\nu}}Z
 =\nm{\mathcal R_1a_1}p{X_1}\nm{\mathcal R_2e_{2,\nu}}p{X_2}
 \lesssim1
\]
by Lemma~\ref{lem:onebound} and the uniform boundedness of the finitely
many basis functions. Type \textup{(iii)} follows by symmetry.
For type \textup{(iv)}, use $\hn aZ\lesssim\nm a2Z\leq1$.
\end{proof}

For $f\in C^\infty(Z)$ let $F=Gf\in\mathscr H_Z$.
Write $\mathcal Z=Z\times(0,T)^2$ and, for $z=(y_1,y_2,t,s)\in\mathcal Z$,
set $B_z=B(y_1,bt)\times B(y_2,bs)$ and
$\dd\nu(z)=\dd\mu(y)\dt\ds$.
The normalization of the square function gives
\[
 \mathfrak A_bF(x)^2=\int_{\mathcal Z}|F(z)|^2
 \frac{\one_{B_z}(x)}{|B_z|}\dd\nu(z),\qquad
 \nm{\mathfrak A_bF}2Z^2=\|F\|_{\mathscr H_Z}^2 .
\]
Fix $0<\eta<1/2$. For $k\in\mathbb Z$ and open $O\subset Z$, put
\[
 \Lambda_k=\{\mathfrak A_bF>2^k\},\qquad
 O_k=\Lambda_k^{(\eta)},\qquad
 \mathcal T_b(O)=\{z\in\mathcal Z:B_z\subset O\}.
\]
The sets $\Lambda_k$ are open by Fatou's lemma, since each $B_z$ is
open. The uncentered maximal operator gives open sets $O_k$ with
$\Lambda_k\subset O_k$ and $|O_k|\lesssim_\eta|\Lambda_k|$ by
\eqref{eq:halo}. Define
\[
 E_k=\mathcal T_b(O_k)\setminus\mathcal T_b(O_{k+1}),\qquad
 F_k=F\one_{E_k}.
\]

\begin{lem}\label{lem:layers}
 With the notation above, the expansion
 \[
 F=\sum_{k\in\mathbb{Z}}F_k
 \]
 converges unconditionally in $\mathscr{H}_Z$.
 Moreover,
 \begin{equation}\label{eq:tentenergy}
  \|F_k\|_{\mathscr{H}_Z}^2
  \lesssim 2^{2k}|\Lambda_k|,
  \qquad
  \sum_{k\in\mathbb{Z}}2^{kp}|\Lambda_k|
  \lesssim_p\nm{\mathfrak{A}_bF}pZ^p.
 \end{equation}
\end{lem}
\begin{proof}
Let $D=\{x:\mathfrak A_bF(x)=0\}$. By Tonelli's theorem,
\[
 0=\int_D(\mathfrak A_bF)^2\dd\mu
 =\int_{\mathcal Z}|F(z)|^2\frac{|B_z\cap D|}{|B_z|}\dd\nu(z).
\]
Thus for almost every $z$ with $F(z)\ne0$,
$|B_z\cap\Lambda_k|/|B_z|$ tends to 1 as $k\to-\infty$.
Once it exceeds $\eta$, the entire rectangle $B_z$ lies in $O_k$.
On the other hand, $|O_k|\lesssim2^{-2k}\|F\|_{\mathscr H_Z}^2$
tends to 0 as $k\to\infty$. Since the $O_k$ are nested,
almost every such $z$ belongs to exactly one $E_k$.
The resulting orthogonal decomposition converges unconditionally
in $\mathscr H_Z$.
If $z\in E_k$, choose $w\in B_z\setminus O_{k+1}$. Then
\[
 |B_z\cap\Lambda_{k+1}|/|B_z|
 \leq\Mstr\one_{\Lambda_{k+1}}(w)\leq\eta .
\]
Since $B_z\subset O_k$, we have $|B_z\cap(O_k\setminus\Lambda_{k+1})|
\geq(1-\eta)|B_z|$. Tonelli's theorem therefore gives
\[
 (1-\eta)\|F_k\|_{\mathscr H_Z}^2
 \leq\int_{O_k\setminus\Lambda_{k+1}}(\mathfrak A_bF)^2\dd\mu
 \leq2^{2(k+1)}|O_k|\lesssim 2^{2k}|\Lambda_k|.
\]
The second estimate in \eqref{eq:tentenergy} follows by integrating
$\sum_{2^k<\mathfrak A_bF(x)}2^{kp}\lesssim_p(\mathfrak A_bF(x))^p$
over $Z$.
\end{proof}

\begin{proof}[Proof of Theorem~\ref{thm:productatom}]
We first prove the converse, which will also justify regrouping the
series constructed below. For every finite index set $\mathscr F$,
Corollary~\ref{cor:atoms} gives
\[
 \hn{\sum_{j\in\mathscr F}\lambda_ja_j}Z^p
 \leq\sum_{j\in\mathscr F}|\lambda_j|^p\hn{a_j}Z^p
 \lesssim\sum_{j\in\mathscr F}|\lambda_j|^p.
\]
By completeness, every such series with $\ell^p$ coefficients converges
unconditionally in $H^p(Z)$ and satisfies the asserted bound.
Remark~\ref{re1} gives convergence in distributions.

For the construction, first take $f\in C^\infty(Z)$ and write
$f=f^{hh}+f^{h\ell}+f^{\ell h}+f^{\ell\ell}$, where
\begin{align*}
 f^{hh}&=(I-\Pi_1)(I-\Pi_2)f, & f^{h\ell}&=(I-\Pi_1)\Pi_2f,\\
 f^{\ell h}&=\Pi_1(I-\Pi_2)f, & f^{\ell\ell}&=\Pi_1\Pi_2f .
\end{align*}
These four terms correspond to the four types of atoms in
Definition~\ref{def:all}.

By \eqref{eq:prepr} and Lemma~\ref{lem:layers},
$f^{hh}=\Q_1\Q_2F$ with $F=Gf=\sum_kF_k$ in $\mathscr H_Z$.
We subdivide each layer so that the synthesis of each piece is supported
in a product of balls contained in $O_k$.
Choose $\eps>0$ with $c_Q+2\eps<b/2$. Put $\tau_j=T2^{-j}$ and
$I_j=(\tau_j/2,\tau_j]\cap(0,T)$ for $j\geq0$.
At scale $j$, partition each $X_i$ into finitely many measurable sets
of diameter at most $\eps\tau_j$. The resulting boxes
\[
 W=D_1\times D_2\times I_j\times I_\ell,
 \qquad \diam D_1\leq\eps\tau_j,\quad \diam D_2\leq\eps\tau_\ell,
\]
which cover $\mathcal{Z}$ up to a set of measure zero.
For each such box $W$. Write $F_{k,W}=F_k\one_W$ and
$b_{k,W}=\Q_1\Q_2F_{k,W}$. Choose $y_i^*\in D_i$ and put
\[
 K_W=\overline B(y_1^*,(c_Q+\eps)\tau_j)
       \times\overline B(y_2^*,(c_Q+\eps)\tau_\ell).
\]
Finite propagation places the support of $b_{k,W}$ in $K_W$.
Indeed, the first kernel can contribute only when
$\dist(x_1,y_1^*)\leq c_Qt+\eps\tau_j$, and similarly for the
second kernel. Also $\Pi_i b_{k,W}=0$ for $i=1,2$, since each
$Q_t^{(i)}$ is self-adjoint and vanishes on $\mathscr{P}_{i,N_i}$.
For each nonzero $F_{k,W}$, take $z=(y_1,y_2,t,s)\in W\cap E_k$.
For $x\in K_W$ we have
\[
 \dist(x_1,y_1)\leq(c_Q+2\eps)\tau_j<bt,\qquad
 \dist(x_2,y_2)\leq(c_Q+2\eps)\tau_\ell<bs.
\]
Thus $K_W\subset B_z\subset O_k$. This argument also covers the
largest scales, where a ball may fill an entire factor.

We next group these localized pieces according to maximal dyadic rectangles. By adjacency, choose a grid pair $\mathscr D^{\tau(W)}$ and a rectangle
$Q_W$ in that pair with $K_W\subset Q_W$ and $|Q_W|\lesssim|K_W|$.
For the closed balls in $K_W$ we may first double their radii.
Enclose $Q_W$ in a product of geodesic balls $\widetilde B_W$ of
comparable measure. Since $K_W\subset O_k$, we have
\[
 \Mstr\one_{O_k}(x)\geq\frac{|K_W|}{|\widetilde B_W|}\gtrsim1
 \qquad (x\in Q_W).
\]
Hence $Q_W\subset U_k:=O_k^{(\theta_0)}$ for a fixed sufficiently
small $\theta_0>0$. The grids are rooted, so there are only finitely
many ancestors in each coordinate. Choose one
$R_k(W)\in\mathscr M_{\mathscr D^{\tau(W)}}(U_k)$ containing $Q_W$.
For each grid pair $\mathscr D^\tau$ and each
$R\in\mathscr M_{\mathscr D^\tau}(U_k)$, define
\[
 F_{k,\tau,R}=\sum_{\substack{W:\,\tau(W)=\tau\\R_k(W)=R}}F_{k,W},
 \qquad F_{k,\tau}=\sum_R F_{k,\tau,R}.
\]
Denote $b_{k,\tau,R}=\Q_1\Q_2F_{k,\tau,R}$ and $b_{k,\tau}=\Q_1\Q_2F_{k,\tau}$, respectively. Each nonzero piece is assigned exactly
once, so disjointness of the boxes gives
\[
 \sum_{\tau,R}\|F_{k,\tau,R}\|_{\mathscr H_Z}^2=\|F_k\|_{\mathscr H_Z}^2,
 \qquad \|F_{k,\tau}\|_{\mathscr H_Z}\leq\|F_k\|_{\mathscr H_Z}.
\]
Applying the bounded synthesis operator to these orthogonal sums
gives $b_{k,\tau}=\sum_R b_{k,\tau,R}$ unconditionally in $L^2(Z)$
and, by \eqref{eq:tentenergy},
\[
 \nm{b_{k,\tau}}2Z^2+\sum_R\nm{b_{k,\tau,R}}2Z^2
 \lesssim\|F_k\|_{\mathscr H_Z}^2\lesssim 2^{2k}|\Lambda_k|.
\]
Multiplication by $\one_{R^c}$ and the projections $\Pi_1,\Pi_2$
are bounded on $L^2(Z)$ and annihilate every $b_{k,W}$ assigned to $R$.
Thus $b_{k,\tau,R}$ is supported in $R$ and satisfies both sets of
moment conditions. In particular, $b_{k,\tau}$ vanishes almost everywhere
outside $U_k$.

Set $V_k=U_k^{(\theta)}$ as in Definition~\ref{def:strong}.
Since $\Lambda_k\subset O_k\subset U_k\subset V_k$, repeated use of
\eqref{eq:halo} gives $|\Lambda_k|\leq|V_k|\lesssim|\Lambda_k|$.
Omitting zero terms, set
\[
 \lambda_k=C_1\,2^k|V_k|^{1/p},\qquad
 a_{k,\tau}=b_{k,\tau}/\lambda_k,\qquad
 a_{k,\tau,R}=b_{k,\tau,R}/\lambda_k .
\]
Then
\[
 \nm{a_{k,\tau}}2Z^2+\sum_R\nm{a_{k,\tau,R}}2Z^2
 \lesssim C_1^{-2}|V_k|^{1-2/p}.
\]
Choosing $C_1$ sufficiently large makes each $a_{k,\tau}$ a strong
product atom. Since the number of grid pairs is finite,
\eqref{eq:tentenergy} and \eqref{eq:prepr} yield
\[
 \sum_{k,\tau:\,a_{k,\tau}\ne0}|\lambda_k|^p
 \lesssim\sum_k2^{kp}|\Lambda_k|
 \lesssim\nm{\mathfrak A_b(Gf)}pZ^p\lesssim\hn fZ^p .
\]
By bounded synthesis, $f^{hh}=\sum_{k,\tau}\lambda_ka_{k,\tau}$
in $L^2(Z)$ and hence in $H^p(Z)$.

Write
\[
 f^{\ell h}=\sum_{\nu=1}^{q_1}e_{1,\nu}\otimes g_\nu,\qquad
 g_\nu=(I-\Pi_2)h_\nu,\qquad
 h_\nu(x_2)=\inner{f(\cdot,x_2)}{e_{1,\nu}}_{L^2(X_1)} .
\]
To estimate $h_\nu$, fix $z_2\in\Gamma_{\beta_2}(x_2)$ and put
$v_{z_2}(y_1)=\mathcal P_{z_2}(f(y_1,\cdot))$.
Since $\mathcal N_1 v_{z_2}(x_1)\leq\mathcal N_\beta f(x_1,x_2)$,
orthogonality and \eqref{eq:proj} in the first variable give
\[
 |\mathcal P_{z_2}h_\nu|
 =|\inner{\Pi_1v_{z_2}}{e_{1,\nu}}|
 \leq\nm{\Pi_1v_{z_2}}2{X_1}
 \lesssim\inf_{x_1\in X_1}\mathcal N_\beta f(x_1,x_2).
\]
Taking the supremum in $z_2$ and applying Lemma~\ref{lem:high} to
$h_\nu$ gives the same bound for $\mathcal N_2g_\nu(x_2)$.
Since $\sigma_1(X_1)=1$ and $q_1$ is fixed, Lemma~\ref{lem:radial} gives
\[
 \sum_{\nu=1}^{q_1}\hn{g_\nu}{X_2}^p
 \lesssim\nm{\mathcal N_\beta f}pZ^p\lesssim\hn fZ^p .
\]
Apply Theorem~\ref{thm:oneatom} to each $g_\nu$ and tensor its expansion
with $e_{1,\nu}$, we obtain
	\[
f^{\ell h}
=\sum_{\nu=1}^{q_1}\sum_j
\lambda_{\nu,j}\,e_{1,\nu}\otimes a_{\nu,j},
\]
which is an expansion in atoms of type \textup{(iii)}
satisfying
\[
\sum_{\nu=1}^{q_1}\sum_j|\lambda_{\nu,j}|^p
\lesssim\sum_{\nu=1}^{q_1}\hn{g_\nu}{X_2}^p
\lesssim\hn fZ^p.
\]
This preserves convergence in $H^p(Z)$ by the
factorization of the radial maximal function used in
Corollary~\ref{cor:atoms}. We obtain atoms of type \textup{(iii)}
with the desired coefficient bound. Interchanging the factors gives
atoms of type \textup{(ii)} for $f^{h\ell}$.

Finally, \eqref{eq:distribution} bounds the finitely many coefficients
of $f^{\ell\ell}=\Pi_1\Pi_2f$, so $\nm{f^{\ell\ell}}2Z\lesssim\hn fZ$.
If nonzero, this term is a atom of type \textup{(iv)} multiplied
by its $L^2(Z)$ norm. This completes the construction for smooth $f$.

For $f\in H^p(Z)$, choose smooth $f_j$ with
$\hn{f-f_j}Z^p\leq2^{-j}\hn fZ^p$ for $j\geq1$ and put $f_0=0$.
As in the proof of Theorem~\ref{thm:oneatom},
\[
 f=\sum_{j\geq1}(f_j-f_{j-1})\quad\text{in }H^p(Z),\qquad
 \sum_{j\geq1}\hn{f_j-f_{j-1}}Z^p\lesssim\hn fZ^p.
\]
Combining the expansions of these differences gives the same bound
for the sum of the $p$th powers of all coefficients. The converse
estimate at the start of the proof justifies this regrouping and
gives the claimed quasi-norm equivalence. When $p=1$, convergence
also holds in $L^1(Z)$, since the inequality
$\nm h1Z\leq\nm{\mathcal R h}1Z$ for smooth $h$ extends by completion.
\end{proof}

\section{Spectral Poisson characterizations of Hardy spaces}\label{sec:spectral}
\hspace{4mm}
In this section we extend the maximal function and area integral
characterizations of Chen, Fan, Hu and Wang~\cite[Theorem~1.3]{r18}
from $p=1$ to the range $0<p\leq1$. For $f\in L^1(Z)$ with
$E_1f=E_2f=0$, they characterized $H^1(Z)$ by the radial maximal
functions, nontangential maximal functions and area integrals
of the ball and spectral Poisson extensions. We establish the
corresponding $H^p(Z)$ characterizations and remove the cancellation
assumption by adjoining the two one-parameter terms and the constant
term to the mixed area integral. 

Recall from Section~\ref{sec:ball} that $L_i=-\Delta_{X_i}$,
$\gamma_i=(d_i-2)/2$, $A_i=(L_i+\gamma_i^2)^{1/2}$ and
$D_i=A_i-\gamma_i$.
Write
\[
 \Lambda_i=\sqrt{L_i},\qquad P_t^{(i)}=e^{-t\Lambda_i},
 \qquad C_t^{(i)}=e^{-tD_i}.
\]
On $\HH_{i,k}$ the eigenvalues of $\Lambda_i$ and $D_i$ are
$\sqrt{k(k+d_i-2)}$ and $k$, respectively. Thus the two semigroups
agree on the circle. In higher dimensions we compare them by integral
formulas in the time variable.
For $y=(y_1,y_2)\in Z$ and $t=(t_1,t_2)\in(0,\infty)^2$, let
\[
 U(y,t)=\big(P_{t_1}^{(1)}P_{t_2}^{(2)}f\big)(y),\qquad
 \nabla_i^\perp=(\nabla_{X_i},\partial_{t_i}).
\]
For $a>0$, define the cylindrical cones
\[
 \Gamma_{i,a}^{\spc}(x_i)
 =\{(y_i,t_i)\in X_i\times(0,\infty):\dist(x_i,y_i)<at_i\},
 \qquad
 \Gamma_a^{\spc}(x)=\prod_{i=1}^2\Gamma_{i,a}^{\spc}(x_i).
\]
Put $V_i(t_i)=\sigma_i(B(x_i,t_i))$ and
$\dd\nu_i(y_i,t_i)=t_i\dd\sigma_i(y_i)\dd t_i/V_i(t_i)$.
Following~\cite[(5.2)]{r18}, we define, for fixed $a,b>0$,
\begin{align*}
 \mathcal R^{\spc}f(x)
 &=\sup_{t_1,t_2>0}|U(x,t)|,\\
 \mathcal N_a^{\spc}f(x)
 &=\sup_{(y,t)\in\Gamma_a^{\spc}(x)}|U(y,t)|,\\
 \mathcal A_b^{\spc}f(x)^2
 &=\int_{\Gamma_b^{\spc}(x)}
 |(\nabla_1^\perp\otimes\nabla_2^\perp)U(y,t)|^2
 \dd\nu_1(y_1,t_1)\dd\nu_2(y_2,t_2).
\end{align*}
Here the mixed gradient includes the spatial and time derivatives
in each variable. We denote the corresponding one-parameter operators
on $X_i$ by $\mathcal R_i^{\spc}$, $\mathcal N_{i,a}^{\spc}$ and
$\mathcal A_{i,b}^{\spc}$.
Since each $P_t^{(i)}$ preserves constants, only $f_{11}$
contributes to $\mathcal A_b^{\spc}f$. With the notation of \eqref{eq:blocks}, define
\begin{align*}
 \area_b^{\spc}f
 &=\big[(\mathcal A_b^{\spc}f_{11})^2
       +(\mathcal A_{1,b}^{\spc}g_{10})^2
       +(\mathcal A_{2,b}^{\spc}g_{01})^2+|c|^2\big]^{1/2},\\
 \area_{i,b}^{\spc}g
 &=\big[(\mathcal A_{i,b}^{\spc}(I-E_i)g)^2+|E_i g|^2\big]^{1/2}.
\end{align*}

\begin{thm}\label{thm:spectral}
Let $0<p\leq1$ and $a,b>0$. For $g\in H^p(X_i)$ and $f\in H^p(Z)$,
we have
\begin{align*}
 \hn g{X_i}
 &\asymp\nm{\mathcal R_i^{\spc}g}p{X_i}
 \asymp\nm{\mathcal N_{i,a}^{\spc}g}p{X_i}
 \asymp\nm{\area_{i,b}^{\spc}g}p{X_i},\\
 \hn fZ
 &\asymp\nm{\mathcal R^{\spc}f}pZ
 \asymp\nm{\mathcal N_a^{\spc}f}pZ
 \asymp\nm{\area_b^{\spc}f}pZ .
\end{align*}
In particular, the spectral and ball Poisson quasi-norms give the
same completions of smooth functions. On $Z$ they are also equivalent to
\[
 \inf_{f=\sum_j\lambda_ja_j}
 \left(\sum_j|\lambda_j|^p\right)^{1/p},
\]
where the infimum is taken over the atomic decompositions in
Theorem~\ref{thm:productatom}. The constants depend only on $p$,
the dimensions and the fixed $a,b$.
\end{thm}

We first compare the radial maximal functions. In the one-parameter
setting we omit the index $i$ and write $P_t=e^{-t\sqrt L}$ and
$C_t=e^{-tD}$. Let $J_\nu$ and $I_\nu$ denote the Bessel and modified
Bessel functions of the first kind, respectively.

\begin{lem}\label{lem:bessel}
If $\gamma>0$, then for every finite spherical harmonic sum $g$
and every $t>0$,
\begin{align}
 P_tg&=e^{-\gamma t}C_tg+\gamma t\int_t^\infty e^{-\gamma s}
 \frac{I_1(\gamma\sqrt{s^2-t^2})}{\sqrt{s^2-t^2}}C_sg\dd s,
 \label{eq:pos}\\
 C_tg&=e^{\gamma t}\left[P_tg-\gamma t\int_t^\infty
 \frac{J_1(\gamma\sqrt{s^2-t^2})}{\sqrt{s^2-t^2}}P_sg\dd s\right].
 \label{eq:signed}
\end{align}
The weights in \eqref{eq:pos} are nonnegative and have total mass 1.
The signed measures in \eqref{eq:signed} have uniformly bounded total
variation for $0<t\leq1$. If $\gamma=0$, then $P_t=C_t$.
\end{lem}
\begin{proof}
For $\lambda>0$, put
\[
 h(t,s)=J_0(\gamma\sqrt{s^2-t^2}),\qquad
 F(t)=\int_t^\infty e^{-\lambda s}h(t,s)\dd s .
\]
The Bessel equation gives $h_{tt}=h_{ss}+\gamma^2h$.
Since $h(t,t)=1$ and $(h_t+h_s)(t,t)=0$, differentiating twice
and integrating by parts in $s$ gives
\[
 F''(t)=(\lambda^2+\gamma^2)F(t).
\]
Moreover, $F'(0)=-1$ and $F(t)\to0$ as $t\to\infty$.
Solving this equation and evaluating $-F'(t)$ gives
\[
 e^{-t\sqrt{\lambda^2+\gamma^2}}
 =e^{-t\lambda}-\gamma t\int_t^\infty e^{-\lambda s}
 \frac{J_1(\gamma\sqrt{s^2-t^2})}{\sqrt{s^2-t^2}}\dd s .
\]
Replacing $J_0$ by $I_0$ gives the same identity with
$\sqrt{\lambda^2-\gamma^2}$ on the left and a plus sign and $I_1$
on the right, initially for $\lambda>\gamma$.
The standard bounds~\cite{r22}
\[
 |J_1(v)|\lesssim\min\{v,v^{-1/2}\},\qquad
 0\leq I_1(v)\lesssim ve^v(1+v)^{-3/2}\qquad(v>0)
\]
allow passage to $\lambda=0$ and $\lambda=\gamma$, respectively,
by dominated convergence. Substituting $\lambda=\sqrt{k(k+2\gamma)}$
in the first identity and $\lambda=k+\gamma$ in the second proves
\eqref{eq:signed} and \eqref{eq:pos} on $\HH_k$.
Taking $g=1$ in \eqref{eq:pos} gives the mass assertion.
For $0<t\leq1$, the quotient involving $J_1$ in \eqref{eq:signed}
is bounded on $t<s\leq2$ and is $O_\gamma(s^{-3/2})$ for $s\geq2$.
This proves the total variation bound.
\end{proof}

The next estimate is uniform over finite families. This uniformity
allows us to take the supremum in one time variable while comparing
the semigroups in the other.

\begin{lem}\label{lem:family}
For $0<p\leq1$ and any finite family $\{g_\omega\}_{\omega\in\Omega}$
of smooth functions on $X$,
\[
 \nm{\sup_{\omega\in\Omega,\,t>0}|C_tg_\omega|}pX
 \asymp\nm{\sup_{\omega\in\Omega,\,t>0}|P_tg_\omega|}pX ,
\]
with constants independent of $\Omega$.
\end{lem}
\begin{proof}
Uniform approximation by finite harmonic sums extends
Lemma~\ref{lem:bessel} to smooth function. By \eqref{eq:pos}, $\sup_{\omega,t}|P_tg_\omega|$ is bounded pointwise
by $\sup_{\omega,t}|C_tg_\omega|$. For $0<t\leq1$, \eqref{eq:signed}
gives $|C_tg_\omega|\lesssim\sup_{s>0}|P_sg_\omega|$.

For $t\geq1$, write $C_t=S_tP_{1/2}$, where $S_t$ has multiplier
$e^{-tk+\sqrt{k(k+2\gamma)}/2}$ on $\HH_k$. Since
$\sqrt{k(k+2\gamma)}\leq k+\gamma$, this multiplier is bounded by
$e^{\gamma/2}e^{-k/2}$. The polynomial growth of the norms of the
harmonic projections on $L^\infty(X)$ gives
$\sup_{t\geq1}\|S_t\|_{\infty\to\infty}<\infty$.
The function $w(y,s)=P_sg_\omega(y)$ satisfies
$(\partial_s^2+\Delta_X)w=0$ on $X\times(0,\infty)$.
The interior $L^p$ estimate at height $1/2$ gives
\[
 \sup_{\omega}\nm{P_{1/2}g_\omega}\infty X^p
 \lesssim_p\int_X\sup_{\omega,\,s>0}|P_sg_\omega(y)|^p\dd\sigma(y).
\]
Together these estimates control the supremum over $t\geq1$ and
complete the proof.
\end{proof}

For smooth $f$, apply Lemma~\ref{lem:family} first in $x_1$ with
the second time parameter as the index, and then in $x_2$ with the
first time parameter as the index. By continuity in time we may
take increasing finite subsets of a countable dense set of times.
Monotone convergence and Fubini's theorem give
\begin{equation}\label{eq:sprad}
 \nm{\mathcal R^{\spc}f}pZ\asymp\nm{\mathcal R f}pZ .
\end{equation}

To compare the spectral maximal functions, fix $0<q<p$.
If $(y,t)\in\Gamma_a^{\spc}(x)$ on one cylinder, let
$r=\min\{t,1\}/4$. The interior $L^q$ estimate on a ball of radius $r$
centered at $(y,t)$ gives
\[
 |P_tg(y)|^q
 \lesssim \frac{1}{V(r)}\int_{B(y,r)}
 (\mathcal R^{\spc}g)^q\dd\sigma
 \lesssim_a M\big((\mathcal R^{\spc}g)^q\big)(x).
\]
For $t\leq1$ the ball $B(y,r)$ lies in a ball centered at $x$ of
comparable measure. For $t>1$ we use $V(r)\asymp1$.
Applying the interior estimates in both variables as in
Lemma~\ref{lem:radial} gives
\[
 \mathcal R^{\spc}f\leq\mathcal N_a^{\spc}f
 \lesssim_{a,q}\big[M_1M_2((\mathcal R^{\spc}f)^q)\big]^{1/q}.
\]
The $L^{p/q}$ maximal inequality proves the equivalence of the two
spectral maximal quasi-norms. For later use, the same interior estimates with $q=1$, together
with \eqref{eq:pos} and \eqref{eq:l2}, give
\[
 \nm{\mathcal N_a^{\spc}f}2Z\lesssim_a\nm{\mathcal R^{\spc}f}2Z
 \leq\nm{\mathcal R f}2Z\lesssim\nm f2Z .
\]
The same argument applies on one--parameter case, also for Hilbert space-valued
function by the mean-value inequality for the norm of a harmonic function.

We next prove the upper bound for the spectral area integral using
the atomic decompositions of Section~\ref{sec:atoms}. On one--parameter case, write $\nabla^\perp=(\nabla_X,\partial_t)$ and
$\dd\nu(y,t)=t\dd\sigma(y)\dd t/V(t)$. As in the proof of
\eqref{eq:areakernel}, set
\[
 [T_b^{\spc}g(x)](y,t)
 =\one_{\Gamma_b^{\spc}(x)}(y,t)\nabla^\perp P_tg(y),
 \qquad \mathcal A_b^{\spc}g(x)=\|T_b^{\spc}g(x)\|_{\mathscr K^{\spc}} .
\]
Here $\mathscr K^{\spc}=L^2(X\times(0,\infty),\dd\nu;\mathbb C^{d+1})$,
where we regard the tangential gradient as a vector in the ambient
space. Denote the kernels of $P_t$ and $T_b^{\spc}$ by $p_t(y,z)$
and $K_b^{\spc}(x,z)$, respectively.

\begin{lem}\label{lem:spker}
For each integer $j\geq0$,
\[
 |\nabla_z^j\nabla^\perp_{y,t}p_t(y,z)|\lesssim_j
 \begin{cases}
 (t+\dist(y,z))^{-d-j},&0<t\leq1,\\
 e^{-ct},&t\geq1 .
 \end{cases}
\]
Consequently, for $x\ne z$,
\[
 \|\nabla_z^jK_b^{\spc}(x,z)\|_{\mathscr K^{\spc}}
 \lesssim_{j,b}\dist(x,z)^{1-d-j}.
\]
Moreover, if $E$ denotes averaging on $X$, then
\[
 \nm{T_b^{\spc}g}2{X;\mathscr K^{\spc}}\lesssim_b\nm{(I-E)g}2X .
\]
The same bounds hold for Hilbert space-valued function, uniformly in the
target space.
\end{lem}
\begin{proof}
Write $r=\dist(y,z)$. For $0<s\leq2$, differentiation of the ball
Poisson kernel $C_s(y,z)=P_{e^{-s}y}(z)$ gives
\[
 |\nabla_y^\ell\nabla_z^j C_s(y,z)|
 \lesssim_j\frac{s}{(s+r)^{d+\ell+j}}\quad(\ell=0,1),\qquad
 |\partial_s\nabla_z^j C_s(y,z)|\lesssim_j(s+r)^{-d-j}.
\]
These estimates give the small-time bound directly when $\gamma=0$.
For $\gamma>0$ let
\[
 k_+(t,s)=\gamma te^{-\gamma s}
 \frac{I_1(\gamma\sqrt{s^2-t^2})}{\sqrt{s^2-t^2}}\qquad(s>t).
\]
The even power series of $I_1(v)/v$ at zero and the large-argument
estimates for $I_1$ and its derivative~\cite{r22} imply that, for
$0<t\leq1$,
\[
 t^{-1}|k_+(t,s)|+|\partial_t k_+(t,s)|
 \lesssim_\gamma
 \begin{cases}
 1,&t\leq s\leq2,\\
 s^{-3/2},&s\geq2 .
 \end{cases}
\]
In particular, $k_+(t,t)$ is defined by continuity.
Differentiate the kernel identity in \eqref{eq:pos} in the source
variable $z$ and once in $y$ or $t$. The time derivative contributes
the additional boundary term $-k_+(t,t)\nabla_z^j C_t(y,z)$.
This term and the derivatives of $e^{-\gamma t}C_t(y,z)$ are
$O((t+r)^{-d-j})$. On $t<s\leq2$ the differentiated integrands
are bounded by a constant times
\[
 \frac{s}{(s+r)^{d+j}}+\frac{ts}{(s+r)^{d+j+1}}
 \lesssim (t+r)^{-d-j}.
\]
For $s\geq2$ the spatial derivatives of $C_s$ are uniformly bounded,
so the remaining integral is bounded as well. This proves the
small-time estimate. For $t\geq1$ the output derivative removes the
constant mode. The first positive eigenvalue of $\sqrt L$ is
$\sqrt{d-1}$, and the differentiated harmonic projection kernels
grow at most polynomially in the degree. Summing the resulting series
gives exponential decay.

On $\Gamma_b^{\spc}(x)$ we have
$t+\dist(y,z)\gtrsim_b t+\dist(x,z)$. Since $V(bt)\asymp_b V(t)$,
integration first in $y$ gives, with $\rho=\dist(x,z)>0$,
\[
 \|\nabla_z^jK_b^{\spc}(x,z)\|_{\mathscr K^{\spc}}^2
 \lesssim_{j,b}\int_0^1\frac{t\dd t}{(t+\rho)^{2(d+j)}}
 +\int_1^\infty te^{-2ct}\dd t
 \lesssim_{j,b}\rho^{2(1-d-j)} .
\]
Finally, Tonelli's theorem and the spectral theorem give
\begin{align*}
 \nm{T_1^{\spc}g}2{X;\mathscr K^{\spc}}^2
 &=\int_0^\infty t\big(\nm{\nabla_X P_tg}2X^2+
                      \nm{\partial_tP_tg}2X^2\big)\dd t\\
 &=2\int_0^\infty t\nm{\sqrt L P_tg}2X^2\dd t
 =\tfrac12\nm{(I-E)g}2X^2 .
\end{align*}
For any fixed $b>0$, the integrand is multiplied by
the factor $V(bt)/V(t)$, which is uniformly bounded in $t>0$. 
For function in a Hilbert space $\mathscr K$, the kernel acts componentwise
and summing the scalar $L^2$ estimates gives the bound with target
$\mathscr K^{\spc}\otimes\mathscr K$.
\end{proof}

\begin{prop}\label{prop:spforward}
For $0<p\leq1$ and $b>0$,
\[
 \nm{\area_{i,b}^{\spc}g}p{X_i}\lesssim\hn g{X_i},\qquad
 \nm{\area_b^{\spc}f}pZ\lesssim\hn fZ .
\]
\end{prop}
\begin{proof}
We first estimate the area functions on atoms. For a local atom $u$
on $X$ supported in $B=B(x_B,r)$, write $4B=B(x_B,4r)$.
The $L^2$ estimate of
Lemma~\ref{lem:spker} and H\"older's inequality give
\[
 \int_{4B}(\mathcal A_b^{\spc}u)^p\dd\sigma
 \lesssim\sigma(B)^{1-p/2}\nm u2X^p\lesssim1 .
\]
For $x\notin4B$, subtract the degree-$N$ Taylor polynomial of
$K_b^{\spc}(x,\cdot)$ in the graph coordinates of
Lemma~\ref{lem:onebound}. The moments against $\mathscr{P}_N$
and the kernel bound in Lemma~\ref{lem:spker} give
\[
 \mathcal A_b^{\spc}u(x)
 \lesssim r^{N+1}\dist(x,x_B)^{-d-N}\nm u1X
 \lesssim r^{N+1-b_p}\dist(x,x_B)^{-d-N}.
\]
Its $p$th power has bounded integral outside $4B$ by \eqref{eq:exponents}.
Local atoms have mean zero. For a global atom both the area integral
and the mean are controlled by its $L^2(X)$ norm.

For a strong product atom $u=\sum_R u_R$, we have $E_1u=E_2u=0$.
The proof of \eqref{eq:hilbertatom} and \eqref{eq:hilberttail}
uses only the kernel bound \eqref{eq:areakernel} and the uniform
Hilbert space-valued $L^2$ estimate. Lemma~\ref{lem:spker} supplies
both for the spectral operators. Thus the two applications of these
estimates in Lemma~\ref{lem:tails} give the same decay factors
for $\mathcal A_b^{\spc}u_R$. Applying the summation argument of
Proposition~\ref{prop:whole} with the same set $W$ gives
\begin{align*}
 \nm{\area_b^{\spc}u}pZ^p
 \lesssim |U|^{1-p/2}
 \left[\nm u2Z^p+\left(\sum_R\nm{u_R}2Z^2\right)^{p/2}\right]\lesssim (|U|/|V|)^{1-p/2}\leq1,
\end{align*}
where $U,V$ are the sets in Definition~\ref{def:strong}.
For the two mixed classes, the four terms in \eqref{eq:blocks} give
the pointwise identity
\[
 \area_b^{\spc}(g_1\otimes g_2)(x)
 =\area_{1,b}^{\spc}g_1(x_1)\,\area_{2,b}^{\spc}g_2(x_2).
\]
The one-parameter atomic bound applies to one factor, and the
$L^2$ estimate applies to the normalized spherical harmonic in the
other. For atoms of type \textup{(iv)}, the $L^2$ bound for the full area
function follows by applying Lemma~\ref{lem:spker} in each variable
and using the orthogonality of the four components.

For finite sums the triangle inequality in the defining Hilbert
spaces and $p$-subadditivity give the required coefficient estimate.
For the expansions in Theorems~\ref{thm:oneatom} and~\ref{thm:productatom},
distributional convergence implies convergence of the Poisson integrals
and their derivatives at every positive time. Fatou's lemma then
gives both assertions.
\end{proof}

For the reverse inequality we prove the spectral analogue of
Theorem~\ref{thm:fixed}. The time derivatives of the spectral Poisson
extension already occur in the cylinder gradient, so the comparison
in Lemma~\ref{lem:shift} is no longer needed.

\begin{prop}\label{prop:spfixed}
Let $a,b>0$. If $f\in L^2(Z)$ satisfies $E_1f=E_2f=0$, then
\begin{equation}\label{eq:spfixed}
 \Phi_\lambda(\mathcal N_a^{\spc}f)
 \lesssim\Phi_\lambda(\mathcal A_b^{\spc}f),\qquad \lambda>0.
\end{equation}
The corresponding estimate holds for mean-zero functions in
$L^2(X;\mathscr K)$, uniformly in the Hilbert space $\mathscr K$.
\end{prop}
\begin{proof}
We first work with finite spherical harmonic sums.
Take $\psi$ and $c_\psi$ from Section~\ref{sec:ball}, with
$\supp\widehat\psi\subset[-\eps,\eps]$ and $0<\eps<b$.
On one--parameter case, put $\mathcal Q_r^{\spc}=\psi(r\sqrt L)$.
For mean-zero $g$ the spectral theorem gives
\[
 P_sg=-c_\psi^{-1}\int_s^\infty
 \mathcal Q_{t-s}^{\spc}\,\partial_tP_tg\dd t .
\]
Indeed, on each eigenspace of $\sqrt L$ with eigenvalue $\xi>0$,
the integral has multiplier
$-\xi\int_s^\infty\psi((t-s)\xi)e^{-t\xi}\dd t=-c_\psi e^{-s\xi}$.
Choose $S>1$ with $bS>\pi$ and, as in \eqref{eq:alltime}, set
\[
 \mathcal U_s^{\spc}H=
 \begin{cases}
 \displaystyle\int_s^\infty\mathcal Q_{t-s}^{\spc}H_t\dd t,
     &0<s\leq S,\\[2mm]
 P_{s-S}\mathcal U_S^{\spc}H,&s>S .
 \end{cases}
\]
Then $P_sg=-c_\psi^{-1}\mathcal U_s^{\spc}(\partial_tP_tg)$ for all
$s>0$. The proof of \eqref{eq:kernel} applies to $\sqrt L$ by finite
propagation for the wave equation associated with $L$. The large-scale
kernel estimates also hold because $\psi(0)=0$ and $\sqrt L$ has a
spectral gap on the mean-zero subspace. These are precisely the kernel
bounds used in Lemma~\ref{lem:synth}. For $s>S$, \eqref{eq:pos} gives
$\sup_{r>0}|P_rh|\leq\sup_{r>0}|C_rh|\lesssim M(|h|)$.
Thus the proof of Lemma~\ref{lem:productsynth} gives
\[
 \nm{\sup_{s_1,s_2>0}
 |\mathcal U_{1,s_1}^{\spc}\mathcal U_{2,s_2}^{\spc}H|}2Z
 \lesssim\|H\|_{\mathcal E_Z}.
\]

For a measurable set $E\subset Z$, use $G_E$, $W_b$ and $\rho_E$
from the proof of Proposition~\ref{prop:local}, with $b_1=b_2=b$.
Set $H=\one_{\{\rho_E\geq1/2\}}\partial_{t_1}\partial_{t_2}U$.
Since $V_i(bt_i)\asymp_b V_i(t_i)$, Tonelli's theorem gives
\[
 \|H\|_{\mathcal E_Z}^2
 \leq 2\int_{Z\times(0,\infty)^2}
 |\partial_{t_1}\partial_{t_2}U(y,t)|^2
 \rho_E(y,t)t_1t_2\dd\mu(y)\dd t_1\dd t_2
 \lesssim_b\int_E(\mathcal A_b^{\spc}f)^2\dd\mu .
\]
For $x\in G_E$ the cutoff preserves all terms in the reconstruction.
Indeed, if $s_i\leq S$, finite propagation requires
$\dist(x_i,y_i)\leq\eps(t_i-s_i)<bt_i$. If $s_i>S$, only $t_i>S$
occurs and $B(y_i,bt_i)=X_i$. In either case $x\in W_b(y,t)$, so
\eqref{eq:shadow-density} gives $\rho_E(y,t)\geq1/2$.
Writing $\psi_i$ for the multiplier in the $i$th variable, we obtain
\[
 U(x,s)=(c_{\psi_1}c_{\psi_2})^{-1}
 \mathcal U_{1,s_1}^{\spc}\mathcal U_{2,s_2}^{\spc}H(x),
 \qquad x\in G_E .
\]
The maximal estimate above implies
$\int_{G_E}(\mathcal R^{\spc}f)^2\dd\mu
 \lesssim\int_E(\mathcal A_b^{\spc}f)^2\dd\mu$.
Taking $E=\{\mathcal A_b^{\spc}f\leq\lambda\}$ and using
$\mu(G_E^c)\lesssim\mu(E^c)$ gives
\begin{equation}\label{eq:spradfixed}
 \Phi_\lambda(\mathcal R^{\spc}f)
 \lesssim\Phi_\lambda(\mathcal A_b^{\spc}f).
\end{equation}
The one-parameter proof is identical, using Lemma~\ref{lem:synth}.
Fix $\eta>a$ and let $w(y,t)=P_tg(y)$ on $X\times(0,\infty)$.
We claim that
\begin{equation}\label{eq:sposc}
 |w(y,t)-w(x,t)|\lesssim_{a,\eta}\mathcal A_\eta^{\spc}g(x)
 \qquad\big((y,t)\in\Gamma_a^{\spc}(x)\big).
\end{equation}
Let $r=\min\{t,1\}$ and join $x$ to $y$ by a minimizing geodesic
at height $t$. Its length is at most $\min\{at,\pi\}\lesssim_a r$.
For every point $(\xi,t)$ on the path, the cylinder ball
$D=B_{X\times\mathbb R}((\xi,t),cr)$ lies in $\Gamma_\eta^{\spc}(x)$
if $c<1/2$ and $a+c<\eta(1-c)$. Indeed, for $(z,s)\in D$,
$\dist(x,z)<at+cr<\eta s$.

The cylinder has nonnegative Ricci curvature. Since $w$ is harmonic,
Bochner's formula implies that $|\nabla^\perp w|^2$ is subharmonic.
For Hilbert space-valued $w$ this follows by summing over orthonormal
coordinates. The volume of $D$ is comparable to $r^d$, and
$s/V(s)\gtrsim r^{2-d}$ on $D$. The mean-value inequality gives
\[
 |\nabla^\perp w(\xi,t)|^2
 \lesssim r^{-d}\int_D|\nabla^\perp w(z,s)|^2\dd\sigma(z)\dd s
 \lesssim r^{-2}\mathcal A_\eta^{\spc}g(x)^2 .
\]
Integrating along the geodesic proves \eqref{eq:sposc}.
It follows that
$\mathcal N_a^{\spc}g\leq\mathcal R^{\spc}g+C\mathcal A_\eta^{\spc}g$.
The one-parameter version of \eqref{eq:spradfixed} and the cylindrical
case of Lemma~\ref{lem:aperture} give the one-parameter assertion.
Indeed, the weights $t/V(t)$ and $t/V(\eta t)$ are comparable
for each fixed $\eta>0$.

As in the proof of Theorem~\ref{thm:fixed}, set
\[
 Q_1(x)=\sup_{(y_1,t_1)\in\Gamma_{1,a}^{\spc}(x_1)}
 \left(\int_{\Gamma_{2,\eta}^{\spc}(x_2)}
 |\nabla_2^\perp U(y,t)|^2\dd\nu_2(y_2,t_2)\right)^{1/2}
\]
and define $Q_2$ by interchanging the factors.
For fixed $x_2$, regard $\nabla_2^\perp U$ as a Poisson extension
in the first variable with values in
$L^2(\Gamma_{2,\eta}^{\spc}(x_2),\dd\nu_2;\mathbb C^{d_2+1})$.
Its boundary data have mean zero since $E_1f=0$. Its nontangential
maximal function is $Q_1(\cdot,x_2)$, and Tonelli's theorem identifies
its area integral of $\eta$ with
$\mathcal A_\eta^{\spc}f(\cdot,x_2)$. The one-parameter estimate,
integration in $x_2$ and the symmetric argument using $E_2f=0$ give
\[
 \Phi_\lambda(Q_1)+\Phi_\lambda(Q_2)
 \lesssim\Phi_\lambda(\mathcal A_\eta^{\spc}f)
 \lesssim\Phi_\lambda(\mathcal A_b^{\spc}f).
\]
Splitting $U(y,t)-U(x,t)$ at $U((x_1,y_2),t)$ and applying
\eqref{eq:sposc} in each variable yields
$\mathcal N_a^{\spc}f\leq\mathcal R^{\spc}f+C(Q_1+Q_2)$.
The truncation inequality for $\Theta_\lambda$ and
\eqref{eq:spradfixed} now prove \eqref{eq:spfixed} for finite sums.

Finally, approximate the function in $L^2$ by finite harmonic sums
preserving the required cancellations. The $L^2$ maximal estimate and
Lemma~\ref{lem:spker} give $L^2$ convergence of both quantities.
Since $\Theta_\lambda$ is $2\lambda$-Lipschitz, the estimates pass to
the limit in both the one-parameter and product settings.
\end{proof}

\begin{prop}\label{prop:spreverse}
For $0<p\leq1$ and $b>0$, we have
\[
 \hn g{X_i}\lesssim\nm{\area_{i,b}^{\spc}g}p{X_i},\qquad
 \hn fZ\lesssim\nm{\area_b^{\spc}f}pZ
\]
for $g\in C^\infty(X_i)$ and $f\in C^\infty(Z)$.
\end{prop}
\begin{proof}
Multiply \eqref{eq:spfixed} by $\lambda^{p-3}$ and integrate over
$(0,\infty)$. By Tonelli's theorem and \eqref{eq:layer},
\[
 \nm{\mathcal N_a^{\spc}f_{11}}pZ
 \lesssim_p\nm{\mathcal A_b^{\spc}f_{11}}pZ .
\]
Apply the one-parameter estimate to $g_{10}$ and $g_{01}$ in
\eqref{eq:blocks}. Since the semigroups preserve constants,
$p$-subadditivity gives
\begin{align*}
 \nm{\mathcal N_a^{\spc}f}pZ^p
 \lesssim \nm{\mathcal A_b^{\spc}f_{11}}pZ^p
 +\nm{\mathcal A_{1,b}^{\spc}g_{10}}p{X_1}^p
 +\nm{\mathcal A_{2,b}^{\spc}g_{01}}p{X_2}^p+|c|^p\lesssim\nm{\area_b^{\spc}f}pZ^p .
\end{align*}
The product assertion follows from \eqref{eq:sprad} and
$\mathcal R^{\spc}f\leq\mathcal N_a^{\spc}f$.
On $X_i$, the same argument applies to $g=(I-E_i)g+E_i g$.
\end{proof}

\begin{proof}[Proof of Theorem~\ref{thm:spectral}]
For smooth function, the maximal function comparisons following
Lemma~\ref{lem:family} and Propositions~\ref{prop:spforward}
and~\ref{prop:spreverse} give the stated equivalences.
It remains to identify the extended quasi-norms with the spectral
quantities evaluated on the limiting distributions.
Let $f_j\in C^\infty(Z)$ converge to $f$ in $H^p(Z)$.
By Remark~\ref{re1}, $f_j\to f$ in $\mathcal D'(Z)$.
The spectral Poisson extensions and their derivatives therefore
converge locally uniformly at positive times, as do the extensions
of the one-parameter components. For each of
$\mathcal F=\mathcal R^{\spc},\mathcal N_a^{\spc},\area_b^{\spc}$,
Fatou's lemma gives
\[
 \nm{\mathcal F(f-f_j)}pZ^p
 \leq\liminf_{m\to\infty}\nm{\mathcal F(f_m-f_j)}pZ^p
 \lesssim\liminf_{m\to\infty}\hn{f_m-f_j}Z^p
 \longrightarrow0 .
\]
By sublinearity, $\mathcal F f_j\to\mathcal F f$ in $L^p(Z)$.
The same reasoning applies on each $X_i$.
Theorems~\ref{thm:ball} and~\ref{thm:productatom} now give the
comparisons with the ball Poisson and atomic quasi-norms.
\end{proof}

If $E_1f=E_2f=0$, both full area functions reduce to the respective
mixed area integrals. Combining Theorems~\ref{thm:ball}
and~\ref{thm:spectral} gives the following extension of the
maximal function and area integral equivalences in
\cite[Theorem~1.3]{r18}.

\begin{cor}
Let $0<p\leq1$, $\alpha,\beta\in(0,\pi/2)^2$ and $a,b>0$.
If $f\in H^p(Z)$ satisfies $E_1f=E_2f=0$, then
\begin{align*}
 \hn fZ=\nm{\mathcal R f}pZ
 &\asymp\nm{\mathcal N_\beta f}pZ
 \asymp\nm{\mathcal A_\alpha f}pZ\\
 &\asymp\nm{\mathcal R^{\spc}f}pZ
 \asymp\nm{\mathcal N_a^{\spc}f}pZ
 \asymp\nm{\mathcal A_b^{\spc}f}pZ .
\end{align*}
\end{cor}

\section*{Declaration of AI use}
During the preparation of this manuscript, the authors used ChatGPT to assist with mathematical computations, checking of parts of the proofs, and language editing. The authors take full responsibility for the mathematical arguments and the final content of the manuscript. 

\section*{Acknowledgments}

J. Chen, D. Fan, and M. Wang were partially supported by the National Natural Science Foundation of China under Grant No. 12571109 (J. Chen and D. Fan), Grant No. 12371105 (D. Fan), and Grant No. 12371100 (M. Wang). Additional support was provided  by the National Key R\&D Program of China under Grant No. 2022YFA1005703. 

\end{document}